\documentclass[11pt,a4paper]{article}
\usepackage[T1]{fontenc}
\usepackage{lmodern}
\usepackage[margin=25mm,headheight=14pt]{geometry}
\usepackage{amsmath,amssymb,amsthm,mathtools}
\usepackage{microtype,enumitem,fancyhdr,needspace}
\usepackage{xcolor}
\usepackage[normalem]{ulem}
\usepackage[colorlinks=true,linkcolor=blue!40!black,citecolor=blue!40!black,urlcolor=blue!40!black]{hyperref}
\hypersetup{pdftitle={The Howland-Kato Commutator Problem III},pdfauthor={Richard Froese, Ira Herbst, and Severin Schraven},pdfsubject={Finite-rank classification; trace-norm closure; continuous derivatives; generic failure of second-order regularity}}
\numberwithin{equation}{section}
\newtheorem{theorem}{Theorem}[section]
\newtheorem{proposition}[theorem]{Proposition}
\newtheorem{lemma}[theorem]{Lemma}
\newtheorem{corollary}[theorem]{Corollary}
\theoremstyle{definition}
\theoremstyle{remark}\newtheorem{remark}[theorem]{Remark}
\newcommand{\R}{\mathbb R}
\newcommand{\C}{\mathbb C}

\newcommand{\Pset}{\mathcal P}

\newcommand{\Qform}{\mathcal Q}

\newcommand{\proj}[1]{\lvert #1\rangle\langle #1\rvert}
\DeclareMathOperator{\Tr}{Tr}
\DeclareMathOperator{\rank}{rank}
\DeclareMathOperator{\sech}{sech}
\DeclareMathOperator{\Res}{Res}

\setlist[enumerate]{itemsep=3pt,topsep=5pt}
\setlist[itemize]{itemsep=3pt,topsep=5pt}
\title{The Howland-Kato Commutator Problem III}
\author{Richard Froese\thanks{Department of Mathematics, University of British Columbia,
Vancouver, BC V6T 1Z2, Canada.}
\and Ira Herbst\thanks{Department of Mathematics, University of Virginia,
Charlottesville, VA 22904, USA.}
\and Severin Schraven\thanks{Department of Mathematics, Technical University of Munich,
Boltzmannstr.\ 3, 85748 Garching b.\ M\"unchen, Germany.}}
\begin{document}
\maketitle
\begin{abstract}
We establish the finite-rank case of the Kato commutator conjecture when $ 0 \ne i[f(P),g(Q)]\ge 0$. Recently Frank and Ivanisvili \cite{FI} found a counterexample to the full conjecture. We show that the class of pairs $(f,g)$ introduced by Kato arises as the closure of the finite-rank case in the $L^\infty$ norm and that the Kato conjecture fails generically. In fact generically, the functions $f$ and $g$ are no more smooth than $C^1$ while the Kato conjecture requires analyticity. 
\end{abstract}
\setcounter{tocdepth}{1}

\section{Introduction}
\label{sec:introduction}

Let \(P=- i \,d/dx\) and $Q = \text { multiplication by} \  x$ be the momentum and position
operators on \(L^2(\R)\). For real bounded measurable functions
\(f,g\), called the \emph{symbols}, consider the bounded self-adjoint operator
\begin{equation}\label{eq:commutator}
 C(f,g)= i [f(P),g(Q)].
\end{equation}
We call \((f,g)\) a \emph{positive pair} if
\(0\ne C(f,g)\ge0\). The Howland--Kato problem asks which pairs
have this property. Positivity couples two functions of one variable
through their functional calculi for a pair of noncommuting operators.
We study three consequences of this condition: the classification
of finite-rank commutators, approximation by such commutators, and
the regularity of the symbols at arbitrary rank.

Howland's work on perturbations of dense point spectrum supplied an
early example, and Kato initiated a systematic study of the problem
\cite{Howland,Kato}. For \(r>0\), write
\[
 S_r=\{z\in\C:|\operatorname{Im}z|<r\},\qquad r^*=\frac{\pi}{2r}.
\]
The class \(K_r\) consists of bounded real functions, h, on \(\R\)
with a holomorphic extension to \(S_r\) satisfying
\[
 \operatorname{Im}h(z)\operatorname{Im}z\ge0\qquad \text{for all } z\in S_r.
\]
Note that boundedness is required only on the real axis, not on the whole open strip.
Kato proved that if \(f\in K_r\) and \(g\in K_s\) with
\(rs\ge\pi/2\), their commutator is positive. Decreasing the strip half-widths if necessary, this condition can always be expressed with \(f\in K_r\) and \(g\in K_{r^*}\).
We call a pair of nonconstant symbols a \emph{Kato pair} if this
condition holds after possibly replacing \((f,g)\) by \((-f,-g)\). In \cite{Kato} Kato poses the problem to classify all positive pairs and suggests that possibly
\begin{align*}
    0\neq C(f,g)\geq 0 \qquad \Longleftrightarrow \qquad (f,g) \text{ is a Kato pair.}
\end{align*}
A counterexample to the latter has been found in \cite{FI} by Frank and Ivanisvili; not all positive pairs are Kato pairs. 

This leaves the classification problem wide open. We offer a complete classification of the case when the commutator has finite rank. This extends the rank one result which Kato obtained in \cite{Kato}. The few results which were obtained previously for general positive pairs can be found in  the works of Herbst and Kriete \cite{HK}, Herbst \cite{Herbst} and, Froese and Herbst \cite{FH}. We will build on those ideas and derive a sharp regularity result: a positive pair has a continuous derivative and will generically not be more regular.

\subsection{Finite rank and approximation}

Kato gave a full classification of positive pairs under the additional assumption that the commutator has rank one. Namely, he proved that the Kato pairs with rank one commutator are of the form $$f(x)=B_1 \tanh(\alpha(x-\xi))+f_0, \qquad g(x)=A_1 \tanh(\beta(x-a_1))+g_0$$ with $\alpha,\beta>0$ such that $\alpha \beta= \pi/2$. 
Our first result gives the full finite-rank classification.

\begin{theorem}[Finite-rank classification]\label{thm:finite}
Let \(f,g\in L^\infty(\R;\R)\), and suppose
\[
 0\ne C(f,g)\ge0,\qquad \rank C(f,g)=N<\infty.
\]
After replacing \((f,g)\) by \((-f,-g)\) if necessary and changing
the symbols on null sets,
there are positive integers \(m,n\), positive numbers
\(\alpha,\beta,A_k,B_j\), and real numbers
\(f_0,g_0,\xi_j,a_k\) such that
\begin{align}
 f(\xi)&=f_0+\sum_{j=1}^m B_j\tanh\!\bigl(\alpha(\xi-\xi_j)\bigr),
 \label{intro:finite-f}\\
 g(x)&=g_0+\sum_{k=1}^n A_k\tanh\!\bigl(\beta(x-a_k)\bigr),
 \label{intro:finite-g}\\
 \alpha\beta&=\frac\pi2,\qquad N=mn.
 \label{intro:finite-rank}
\end{align}
The \(\xi_j\) are pairwise distinct, as are the \(a_k\).
Conversely, every pair of this form has a positive commutator of
rank exactly \(mn\).
\end{theorem}

Next we show that a positive commutator stems from a Kato pair if and only if it can be approximated by a finite rank one.

In our setting it is known that $f,g$ are monotone \cite[Theorem 1.3]{HK} and the commutator $C(f,g)$ is trace class \cite[Lemma 5.1]{HK}.
To state this approximation result, normalize the increasing
representatives of a general nonzero positive pair by
\begin{equation}\label{intro:normalization}
 F=\frac{f-f(-\infty)}{[f]},\qquad
 G=\frac{g-g(-\infty)}{[g]},\qquad
 \rho_{F,G}=\frac{C(f,g)}{\Tr C(f,g)}=2\pi C(F,G).
\end{equation}
where $[f] = f(\infty) - f(-\infty) $. The trace formula is \(\Tr C(f,g)=[f][g]/(2\pi)\).
The normalized symbols are continuous cumulative distribution functions, and
\(\rho_{F,G}\) is a positive operator of trace one. Write \(C_b(\R)\)
for the bounded continuous functions on \(\R\), and let
\begin{equation}\label{intro:pair-space}
 \Pset=\left\{(F,G)\in C_b(\R)^2:
 \begin{array}{l}
 F,G\text{ nondecreasing},\quad C(F,G)\ge0,\\
 F(-\infty)=G(-\infty)=0,\\
 F(+\infty)=G(+\infty)=1
 \end{array}\right\}.
\end{equation}
Equip \(\Pset\) with the metric
\begin{equation}\label{intro:uniform-metric}
 d_\infty((F,G),(\widetilde F,\widetilde G))
 =\|F-\widetilde F\|_{L^\infty}+\|G-\widetilde G\|_{L^\infty}.
\end{equation}
This metric defines the topology of uniform convergence of both symbols.
Write \(\mathfrak C=\{\rho_{F,G}:(F,G)\in\Pset\}\), let
\(\mathfrak C_{\mathrm{fin}}\) be its finite-rank members, and let
\(\mathfrak K\) be its members arising from Kato pairs.
We use \(\mathfrak S_1\) for the trace class and
\(\|A\|_{\mathfrak S_1}=\Tr|A|\) for the trace norm, where
\(|A|=(A^*A)^{1/2}\).

\begin{theorem}
\label{thm:closure}
We have
\begin{equation}\label{intro:closure}
 \overline{\mathfrak C_{\mathrm{fin}}}^{\,\|\cdot\|_{\mathfrak S_1}}
 =\mathfrak K.
\end{equation}
Equivalently, a nonzero positive commutator \(C(f,g)\) comes from
a Kato pair if and only if it is a trace-norm limit of positive
finite-rank commutators \( i [f_j(P),g_j(Q)]\), where \(f_j,g_j\)
are bounded real symbols. The approximants may be chosen with
the same trace and, for a Kato pair, at fixed strip half-widths
\(r\) and \(\pi/(2r)\).
\end{theorem}

\subsection{Continuous derivatives and failure of further regularity}

In this section we study the regularity of the symbols of positive pairs. In the finite rank case the symbols are real-analytic by \cite{Herbst, FH} or by the explicit form of Theorem \ref{thm:finite}. For general positive pairs with increasing symbols, Herbst--Kriete
\cite[Theorem~10.1]{HK} proved that \(g'\) is Lipschitz if \(\int_\R \xi^2 f'(\xi)\,d\xi<\infty\), with the corresponding statement after exchanging the symbols.

We show that without any moment assumption, positivity still forces one continuous derivative.
We write \(C_0(\R)\) for the continuous functions that vanish at both ends of the real line.

\begin{theorem}[Continuous representatives of the derivatives]
\label{thm:c1}
If \(f,g\in L^\infty(\R;\R)\) and \(0\ne C(f,g)\ge0\), then
\(f,g\) have \(C^1(\R)\) representatives satisfying
\[
 f',g'\in C_0(\R)\cap L^1(\R).
\]
After replacing \((f,g)\) by \((-f,-g)\) if necessary, both
derivatives are strictly positive at every point of \(\R\).
\end{theorem}

Froese--Herbst \cite[Section~2, especially Theorem~2.6]{FH}
already proved the integral representations
\begin{equation}\label{intro:c1-primitives}
 f(\xi)=f(-\infty)+\int_{-\infty}^{\xi}f'(t)\,dt,
 \qquad
 g(x)=g(-\infty)+\int_{-\infty}^{x}g'(t)\,dt,
\end{equation}
with \(L^1\) densities. Theorem~\ref{thm:c1} proves that those
densities have continuous representatives vanishing at infinity;
in particular, they are bounded and uniformly continuous.

The continuity of the derivatives established in
Theorem~\ref{thm:c1} also allows us to strengthen the representations of \(F'\) and \(G'\) in terms of the eigenfunctions of the normalized commutator obtained by Froese--Herbst.
For a nonzero vector
\(\psi\), let \(\proj{\psi}\) denote the rank-one operator
\(u\mapsto\langle\psi,u\rangle\psi\), and write \(\mathcal F\)
for the unitary Fourier transform. Let
\(\rho_{F,G}=\sum_j\lambda_j\proj{\psi_j}\) be its spectral
decomposition over positive eigenvalues, with orthonormal
eigenfunctions \(\psi_j\). Froese--Herbst's argument gives
\begin{equation}\label{intro:spectral-densities}
 G'(x)=\sum_j\lambda_j|\psi_j(x)|^2,
 \qquad
 F'(\xi)=\sum_j\lambda_j|\mathcal F\psi_j(\xi)|^2
\end{equation}
almost everywhere. After Theorem~\ref{thm:c1}, these identities hold
everywhere for continuous representatives of the eigenfunctions and
their Fourier transforms, and the series converge uniformly on
\(\R\).

A subset of a topological space is \emph{nowhere dense} if its
closure has empty interior.
A property is called generic if it holds on a residual set, whose
complement is a countable union of nowhere dense sets. The generic
set in the next theorem is explicitly a dense \(G_\delta\), that
is, a dense countable intersection of open sets.  Let $C^{1,\alpha}(I)$ be the once differentiable functions on the open interval $I$ whose derivatives are H\"older continuous of index $\alpha$.
\begin{theorem}[Generic failure of $C^{1,\alpha}$ for any $\alpha >0$] \label{thm:generic}
Let \(\mathcal R_\infty\) denote the set of all positive pairs
\((f,g)\) such that
\begin{equation}\label{eq:generic-holder}
 f'\notin C^\alpha(I),\qquad g'\notin C^\alpha(I)
\end{equation}
for every nonempty bounded open interval \(I\subset\R\) and
every \(\alpha>0\). Then \(\mathcal R_\infty\) is a dense \(G_\delta\)
 subset of the space of all positive pairs equipped with
 the product \(L^\infty\) topology. Furthermore, $\mathcal R=\mathcal R_\infty\cap\Pset$ is a dense \(G_\delta\) subset of \((\Pset,d_\infty)\). 
\end{theorem}
Thus neither symbol is \(C^{1,\alpha}\) on any nonempty open
interval generically. Combining this with Theorem~\ref{thm:closure} yields generic failure of the Kato conjecture.

\begin{corollary}[The set of Kato pairs is closed and nowhere dense]
\label{thm:nowhere-dense}
The set \(\mathfrak K\) is a closed nowhere dense subset
of \(\mathfrak C\) in trace norm. Equivalently, the normalized Kato
pairs form a closed nowhere dense subset of \((\Pset,d_\infty)\).
The closure of \(\mathfrak C_{\mathrm{fin}}\) is exactly
\(\mathfrak K\).
The same relative closedness and nowhere density hold for Kato pairs
in the space of all pairs with nonzero positive commutator, equipped
with the product \(L^\infty\) topology.
\end{corollary}

\subsection{Organization of the paper}

Section~\ref{fr:sec:finite-proof} proves the finite-rank
classification, Theorem~\ref{thm:finite}. In Section~\ref{cl:section} we establish Theorem~\ref{thm:closure} which shows that the Kato pairs are the closure of the finite-rank pairs.

Section~\ref{c1:section} proves that both symbols of every positive pair are continuously differentiable. Section~\ref{c2:sec:seed} shows that, for a generic positive pair, neither derivative is Hölder continuous of any positive order on any nonempty open interval. Since the symbols of every Kato pair are real analytic, it follows that Kato’s conjecture fails generically.

\section{Finite-rank classification}\label{fr:sec:finite-proof}
Throughout this section we assume the hypotheses of
Theorem~\ref{thm:finite}. Write $C=C(f,g)$, so that
$0\ne C\ge0$ and $\rank C=N<\infty$.

\subsection{Regularity and proof strategy}\label{fr:sec:literature}

Kato's proof of the rank one case essentially boils down to writing the kernel of the commutator as $v_1(x)\overline{v_1(y)}$ and deriving an ODE for the function $v_1$ which can be solved explicitly. This strategy fails once the kernel of the commutator is a linear combination of terms. 

Our strategy is the following: Write the kernel of the commutator as a finite linear combination of functions of the form $v_j(x)\overline{v_j(y)}$. Then we show in Section \ref{fr:sec:continuation} that $f,g$ and all the $v_j$ can be continued meromorphically to the entire complex plane. We then study the poles of $g$ and relate them in Section \ref{fr:sec:strip} to the maximal $r$ for which $g\in K_r$. By a result of Kato \cite{Kato}, we know that
\begin{equation}\label{eq:kato}
 h\in K_r
 \quad\Longleftrightarrow\quad
 h(x)=c+\int_\R\tanh\!\left(\frac{\pi}{2r}(x-a)\right)\,d\mu(a),
 \quad \text{for all } x\in S_r.
\end{equation}
Here $\mu$ is a finite Borel measure.
By suitable residue computations we will show in Section \ref{fr:sec:atoms} that $\mu$ consists of a finite number of atoms and conclude the proof Theorem \ref{thm:finite}.

\subsection{The kernel and global meromorphic continuation}\label{fr:sec:continuation}

After replacing both symbols by their negatives if necessary, we
choose increasing representatives as in \cite[Theorem~1.3]{HK}.
Lemma~7.1 and Theorem~7.2 of that paper give
$C^1$ representatives with $f',g'>0$ and $f',g'\in\mathcal S(\R)$. In the following we will always assume that we are working with those representatives.

Additionally, we know from \cite[Theorem 5.1]{FH} that there exists $\delta>0$ such that 
\begin{equation} \label{eq:exponential moment}
    \int_{\mathbb{R}} e^{\delta \vert \xi\vert } f'(\xi) d\xi <\infty.
\end{equation}
For the increasing representatives fixed above, we have $[f]>0$. Set
\begin{equation}\label{fr:eq:H}
 p(\xi)=\frac{f'(\xi)}{[f]},\qquad
 H(t)=\int_\R e^{ i  t\xi}p(\xi)\, d\xi,\qquad
 h(t)=\frac{H(t)}t.
\end{equation}
The function $H$ is holomorphic in an initial strip by \eqref{eq:exponential moment},
with $H(0)=1$; $h$ has a simple pole of residue one at zero.
Writing $C(x,y)$ for the integral kernel of $C$, the kernel formula
in \cite[Lemma~2.3]{HK} and the spectral theorem give linearly
independent functions $v_1,\ldots,v_N\in L^2(\R)$, spanning the
range of $C$, such that the normalized kernel is
\begin{equation}\label{fr:eq:kernel}
 K(x,y):=\frac{2\pi}{[f]}C(x,y)
 =(g(x)-g(y))h(x-y)
 =\sum_{\ell=1}^{N}v_\ell(x)\overline{v_\ell(y)}.
\end{equation}
These functions are analytic in a common strip by
\cite[Theorem~5.1]{FH}.
The pointwise kernel and diagonal identities established in
\cite[Lemma~7.1]{HK}, with this normalization, give
\begin{equation}\label{fr:eq:diag}
 g'(x)=\sum_{\ell=1}^{N}|v_\ell(x)|^2.
\end{equation}
For a meromorphic function write $u^\#(z)=\overline{u(\bar z)}$. In particular, we have then $g^\#=g$, $H^\#(z)=H(-z)$ and $h^\#(z)=-h(-z)$ wherever defined.

For fixed $y$, consider the function $x\mapsto K(x,y)$. By construction the $v_1, \dots, v_N$ are linearly independent and therefore, we can choose $Y=\{y_1,\ldots,y_N\}\subset\R$ such that $(v(y_1), \dots, v(y_N))$ spans all of $\mathbb{C}^N$, where $v(x)=(v_1(x), \dots, v_N(x))$. In particular, $G_Y=(K(y_j,y_k))_{j,k}$ is invertible. For $r_Y(x)=(K(x,y_1),\ldots,K(x,y_N))$, one readily checks that
\begin{equation}\label{fr:eq:interp}
 K(x,y)=r_Y(x)G_Y^{-1}r_Y(y)^*.
\end{equation}
In particular, every $v_\ell$ is a fixed linear combination of
\begin{equation}\label{fr:eq:columns}
 (g(z)-g(y_j))h(z-y_j).
\end{equation}
Taking the diagonal in \eqref{fr:eq:interp} and using \eqref{fr:eq:diag} yields a first-order
differential equation quadratic in $g$, called a Riccati equation:
\begin{equation}\label{fr:eq:riccati}
 g'=a_Yg^2+b_Yg+c_Y.
\end{equation}
Set $d_j=g(y_j)$ and $T_{jk}(z)=(G_Y^{-1})_{jk}h(z-y_j)h^\#(z-y_k)$, then the coefficients of \eqref{fr:eq:riccati} can be written as
\begin{equation}\label{fr:eq:coefficients}
 a_Y=\sum_{j,k=1}^N T_{jk},\qquad
 b_Y=-\sum_{j,k=1}^N (d_j+d_k) T_{jk},\qquad
 c_Y=\sum_{j,k=1}^N d_j d_k T_{jk}.
\end{equation}

It is already known that in the finite-rank case $f,g$ admit a holomorphic extension into a strip \cite[Proposition~3.3]{Herbst} and
\cite[Proposition~5.3]{FH}. Our goal is to obtain quantitative estimates on the size of the strip to which the functions can be meromorphically extended to. 

\begin{lemma}[Meromorphic continuation from a strip]\label{fr:lem:doubling}
If $H=th$ has a holomorphic continuation to $S_R$, then $g$ and all
$v_\ell$ continue meromorphically to $S_R$, and $h$ continues
meromorphically to $S_{2R}$.
\end{lemma}
\begin{proof}
\emph{Step 1: removal of the apparent poles of the coefficients.}
In $S_R$ the coefficients in \eqref{fr:eq:coefficients} have possible poles
only at $Y$, of order at most two. Indeed, $d_j, G_Y^{-1}$ do not depend on $z$ and $h(z-y_j)$ has only a simple pole at $z=y_j\in Y$. Choose a disjoint set $\widetilde Y$ with invertible matrix $G_{\widetilde Y}$, obtained by a sufficiently small perturbation of the points of $Y$. Invertibility is preserved by continuity, and the perturbed points can be chosen outside $Y$. We combine the two Riccati identities to remove these poles. Put
\[
 D_Y(z)=\prod_{j=1}^{N}(z-y_j)^2,
 \qquad D_{\widetilde Y}(z)=\prod_{j=1}^{N}(z-\widetilde y_j)^2.
\]
These polynomials are coprime as $Y,\Tilde{Y}$ are disjoint. Therefore, we can choose polynomials $P_0,Q_0$ such that
$P_0D_Y+Q_0D_{\widetilde Y}=1$. Multiply the two versions of
\eqref{fr:eq:riccati} by $P_0D_Y$ and $Q_0D_{\widetilde Y}$ and add.
This gives
\[
 g'=ag^2+bg+c,
\]
with $a,b,c$ holomorphic throughout $S_R$. 

\emph{Step 2: continuation of $g$ and the functions $v_\ell$.}
We want to represent $g=U/V$ with $U,V$ holomorphic on the strip. Is is well known that $U,V$ are solutions of the following equations
\begin{equation}\label{fr:eq:linear}
 U'=bU+cV,\qquad V'=-aU,\qquad
 U(x_*)=g(x_*),\quad V(x_*)=1
\end{equation}
at a real $x_*$. The solution is holomorphic on the
simply connected strip $S_R$. Its components cannot vanish
simultaneously, by uniqueness for the linear system. Thus $U/V$ is
meromorphic and agrees with the holomorphic solution $g$ already defined
near $x_*$ by uniqueness for the Riccati initial-value problem. It consequently agrees along the real axis. Recall that $v_\ell$ is a linear combination of terms of the form \eqref{fr:eq:columns}, which are all meromorphic on $S_R$. 

\emph{Step 3: continuation of $h$ to the larger strip.}
Near the real axis, we continue the kernel identity \eqref{fr:eq:kernel}, replacing $\overline{v_\ell(y)}$ by $v_\ell^\#(w)$, i.e. by Schwarz reflection we get
\begin{equation} \label{fr:eq:complex}
    (g(z)-g(w))h(z-w)=\sum_{\ell=1}^N v_\ell(z) v_\ell^\#(w).
\end{equation}
We then solve the identity for $h$ at
$z=s+t/2$, $w=s-t/2$, with $s\in\R$. The quotient
\begin{equation}\label{fr:eq:center}
 h(t)=
 \frac{\displaystyle \sum_{\ell=1}^{N}v_\ell(s+t/2)v_\ell^\#(s-t/2)}
 {g(s+t/2)-g(s-t/2)}
\end{equation}
defines a meromorphic continuation to $S_{2R}$. Its denominator is not
identically zero, since it equals $g'(s)t+O(t^3)$ near zero and $g'(s)\neq 0$.
\end{proof}

The preceding lemma can be iterated while $h$ has only its original
pole at zero. A further pole provides a different way to continue:
the kernel identity forces a translation symmetry of $g$. 

\begin{proposition}[Meromorphic continuation to the plane]\label{fr:prop:global}
The functions $g,h,v_1,\ldots,v_N$ extend meromorphically to $\C$, and
\eqref{fr:eq:complex} holds as an identity of meromorphic functions
on \(\C\times\C\).
\end{proposition}
\begin{proof}
Start with the strip supplied by \eqref{eq:exponential moment} and apply
Lemma~\ref{fr:lem:doubling}. If the extended $h$ has no pole except zero,
$H=th$ is holomorphic on the doubled strip, and the lemma applies again.
If this continues indefinitely, the strips exhaust $\C$.

Otherwise a nonzero pole appears at some stage, and we will show that \(g\) can be continued meromorphically to all of \(\C\).
Now, whenever \(h\) is meromorphic on \(S_L\),
\eqref{fr:eq:columns} continues the $v_\ell$ to $S_L$, and
\eqref{fr:eq:center} continues $h$ to $S_{2L}$. Repetition exhausts the
plane even in the presence of poles. Each new formula agrees on the
real axis with the original function, hence on the preceding strip
by the meromorphic identity theorem. 

We now prove that $g$ is meromorphic on the entire complex plane if $h$ has a nonzero pole. Whenever $g,v_\ell$ are meromorphic on $S_R$ and $h$ on $S_{2R}$, the identity \eqref{fr:eq:complex} holds meromorphically on $S_R\times S_R$. Suppose $h$ has a nonzero pole at $\tau\in S_{2R}$. The overlap $S_R\cap(S_R-\tau)$ is nonempty. Choose $w\in S_R \cap(S_R-\tau)$ outside the discrete sets for which $g(w)$, $g(w+\tau)$, $v_\ell^\#(w)$, or
$v_\ell(w+\tau)$ has a pole. The right side of \eqref{fr:eq:complex} is then holomorphic at \(z=w+\tau\), and \(g\) is holomorphic at both \(w\) and \(w+\tau\). The leading Laurent coefficient on the left forces
\begin{equation}\label{fr:eq:period}
 g(w+\tau)=g(w).
\end{equation}
By the identity theorem this holds for all $w\in S_R \cap (S_R-\tau)$. 

There are no nonzero real poles of $h$, because its original values are
analytic near every such point. Hence
$0<|\operatorname{Im}\tau|<2R$. The strips $U_k=S_R+k\tau$,
$k\in\mathbb Z$, cover $\C$, and consecutive strips overlap.
On $U_k$ set $g_k(z)=g(z-k\tau)$. If $z\in U_k\cap U_\ell$ with
$k<\ell$, then $z-j\tau\in S_R$ for every integer $k\leq j\leq\ell$:
their imaginary parts lie between those of the two endpoints.
Repeated use of \eqref{fr:eq:period} therefore gives
$g_k(z)=g_\ell(z)$ as meromorphic functions on the overlap.
Thus these local definitions give a single-valued meromorphic function
on $\C$. The identity $g_{k+1}(z+\tau)=g_k(z)$ shows that this
function is $\tau$-periodic.

We can now combine the continuation from \(S_R\) to \(S_{2R}\)
with the periodic extension just constructed.
Once \(g\) is meromorphic on the plane, the functions in
\eqref{fr:eq:columns} continue the \(v_\ell\) using \(h\), and
the quotient in \eqref{fr:eq:center} continues \(h\) using those
functions. These formulas remain meromorphic even when further
poles occur.

\end{proof}

\subsection{The first pole determines the strip half-width}\label{fr:sec:strip}

In the following we will get quantitative control on the $r$ for which $g\in K_r$ based on the strip where $H$ is holomorphic. This is a straightforward extension of the arguments in \cite[Lemma~3.5]{Herbst} and \cite[Theorem~4.1, Lemma~5.2]{FH}.

\begin{lemma}[Exponential moments and membership in Kato's class]\label{fr:lem:moments}
Suppose $H$ is holomorphic on $|t|<L$, where $0<L\leq\infty$.
Then
\begin{equation} \label{eq: exponential moment}
    \int_\R e^{s|\xi|}p(\xi)\, d\xi<\infty\qquad \text{for all } 0<s<L.
\end{equation}
If $L<\infty$, then $g\in K_{L/2}$; if $L=\infty$, then
$g\in K_r$ for every $r>0$.
\end{lemma}
\begin{proof}
Since $p \in \mathcal{S}(\mathbb{R})$ we can use the absolute convergence of Taylor series to obtain $$ \sum_{j=0}^\infty s^{2j}/(2j)!\int_\mathbb{R} \xi^{2j}p(\xi)d\xi = \sum_{j=0}^\infty |H^{(2j)}(0)s^{2j}/(2j)!| < \infty .$$  From the monotone convergence theorem and the positivity of $p(\xi)$ we learn 
\begin{align*}
   (1/2)\int_\mathbb{R} e^{s|\xi|} p(\xi) d\xi< \int_\mathbb{R} \cosh(s\xi) p(\xi)d\xi<\infty.
\end{align*}
Thus, the analytic continuation of $H(x)$ to $\vert \mathrm{Im} z\vert <L $ is $$H(z) = \int_\mathbb{R} e^{iz\xi} p(\xi) d\xi.$$

We now use the meromorphic kernel identity \eqref{fr:eq:complex}
of Proposition~\ref{fr:prop:global}. Let $z=x+ i  y$ with
$0<|y|<L/2$ and suppose that $g,v_1,\ldots,v_N$ are regular at $z$.
Since $g^\#=g$, setting $w=\overline z$ in \eqref{fr:eq:complex}
gives
\[
 \frac{\operatorname{Im}g(z)}{y}\,H(2 i  y)
 =\sum_{\ell=1}^N |v_\ell(z)|^2\ge0 .
\]
As $H(2 i  y)>0$, we obtain
$\operatorname{Im}z\,\operatorname{Im}g(z)\ge0$.
By continuity, this inequality holds at every regular point of $g$
in the strip $|\operatorname{Im}z|<L/2$.

Since $g$ is holomorphic near the real axis, any pole in this
strip would lie strictly above or below the real axis. On every
sufficiently small circle about such a pole, the imaginary part
of $g$ takes both signs, as is seen from the leading term of its
Laurent expansion. This contradicts the preceding inequality.
Thus, $g$ is holomorphic throughout the strip and satisfies the
required sign condition. Hence $g\in K_{L/2}$ if $L<\infty$,
and $g\in K_r$ for every $r>0$ if $L=\infty$.

Alternatively, one can also invoke \cite[Theorem 4.1]{FH} to get from \eqref{eq: exponential moment} to $g\in K_{L/2}$, respectively $g\in K_r$ for all $r>0$.
\end{proof}

For finite \(L>0\), Lemma~\ref{fr:lem:moments} gives
\(g\in K_{L/2}\) when \(H\) is holomorphic on the disc of
radius \(L\) centered at zero.
We now show that a nonzero pole must occur and that
its location supplies an imaginary period, so the nearest pole
determines the strip half-width used below.

\begin{lemma}[Poles of $h$ and periods of $g$]\label{fr:lem:poles}
Every nonzero pole of $h$ is a purely imaginary period of $g$.
All poles of $h$ are simple, and there is a nonzero pole.
\end{lemma}
\begin{proof}
By the pole cancellation argument leading to \eqref{fr:eq:period},
every nonzero pole \(\tau\) is a period of the meromorphic
continuation of \(g\) to the plane.
Schwarz reflection $g^\#=g$ makes $\bar\tau$ a period too, so
$2\operatorname{Re}\tau$ is a real period. Strict increase of $g$ on
$\R$ forces $\operatorname{Re}\tau=0$. Choose $w$ such that $g$
is holomorphic at $w$, $g'(w)\ne0$, each $v_\ell$ is holomorphic
at $w+\tau$, and each $v_\ell^\#$ is finite at $w$.
These conditions exclude only a discrete set. Then
\[
 g(w+\tau+t)-g(w)=t g'(w)+O(t^2),\qquad g'(w)\ne0.
\]
Holomorphy of the right side of \eqref{fr:eq:complex} at \(z=w+\tau\)
then allows only a simple pole of $h$. Its pole at zero is already
simple.

If there were no nonzero pole, $H=th$ would be entire and
Lemma~\ref{fr:lem:moments} would give $g\in K_r$ for every $r>0$.
Differentiating Kato's representation \eqref{eq:kato} gives
\[
 0<g'(x)\leq\frac{\pi[g]}{4r},
\]
a contradiction as $r\to\infty$.
\end{proof}

Set
\begin{equation}\label{fr:eq:S}
 S=\min\{|\tau|:\tau\ne0\text{ is a pole of }h\},
 \qquad \beta=\frac\pi S.
\end{equation}
With this we can determine which is the maximal $K_r$ that $g$ belongs to.
\begin{lemma} \label{lm:maximal Kr}
    We have $g\in K_{S/2}$ and for all $r>S/2$ we have $g\notin K_{r}$.
\end{lemma}
\begin{proof}
As the poles of $h$ are discrete and $H$ is holomorphic in an initial strip we get that $S$ is well-defined. A pole at $ i  S$ or
$- i  S$ gives the period $ i  S$ for $g$. Since $H$ is holomorphic
on $|t|<S$, Lemma~\ref{fr:lem:moments} yields
\begin{equation}\label{fr:eq:critical}
 g\in K_{S/2},\qquad g(z+ i  S)=g(z).
\end{equation}
Assume now that $g\in K_r$ for some $r>S/2$. Then $g(x\pm iS/2)$ is finite and by periodicity and Schwarz reflection we get
\begin{align*}
    g(x+iS/2)=g(x-iS/2)=\overline{g(x+iS/2)}.
\end{align*}
Thus, $\mathrm{Im} g(x+iS/2)=0$. As $g\in K_r$ we have on $\{z\in \mathbb{C} \ : \ 0<\mathrm{Im}(z)<r\}$ that $g$ is holomorphic and that $\mathrm{Im}(g)\geq 0$. However, this contradicts the maximum principle, as a constant function $g$ would violate the assumption $0\neq C(f,g)$.
\end{proof}

\subsection{The representing measures have finite support}\label{fr:sec:atoms}\label{fr:sec:fourier-symmetry}
In this section we first show that the representing measure of $g$ is a countable sum of positive point masses, and
then bound the number of these point masses by $N$. 

Retain $S$ and
$\beta=\pi/S$ from \eqref{fr:eq:S}. By \eqref{fr:eq:critical} and Kato's
representation \eqref{eq:kato},
\begin{equation}\label{fr:eq:gmeasure}
 g(x)=g_0+\int_\R\tanh \bigl(\beta(x-a)\bigr)\, \nu(da),
 \qquad\nu\geq0,\quad\nu(\R)=\frac{[g]}2.
\end{equation}
Periodicity and reflection give
\begin{equation}\label{fr:eq:boundaryreal}
 g(x+ i  S/2)=g(x- i  S/2)
 =\overline{g(x+ i  S/2)}
\end{equation}
away from the poles of $g$. Thus, $g$ is real on the boundary (away from poles).
One can recover the representing measure $\nu$ from the boundary values. Namely, \cite[proof of Theorem~3.1, p.~7]{Herbst} and
\cite[proof of Theorem~5.1, p.~13]{FH} yield
\begin{equation}\label{fr:eq:measurelimit}
 \operatorname{Im}g(x+ i  y)\, d x
 \xrightarrow[y\uparrow S/2]{\,w^*\,} S\, \nu(dx).
\end{equation}
More precisely,
\[
 \lim_{y\uparrow S/2}\int_\R\varphi(x)\operatorname{Im}g(x+ i  y)\, d x
 =S\int_\R\varphi(x)\, \nu(dx) \qquad \text{for all } \varphi\in C_c(\R).
\]
With this we can obtain control over the support of $\nu$.
\begin{lemma}
    We have 
    \begin{equation}
        \mathrm{supp}(\nu) \subseteq \left\{ a\in \mathbb{R} \ : \ a+\frac{iS}{2} \text{ is a pole of } g \right\}.
    \end{equation}
    Furthermore, $\vert \mathrm{supp}(\nu)\vert \leq N$.
\end{lemma}
\begin{proof}
We apply \eqref{fr:eq:measurelimit} to the real boundary values of $g$. 
On a compact boundary interval without poles, $g$ extends holomorphically
across the boundary and \eqref{fr:eq:boundaryreal} gives uniform convergence
of its imaginary part to zero. Equation \eqref{fr:eq:measurelimit} shows
that \(\nu\) vanishes there. Consequently, \(\nu\) is supported on the
discrete set of real points \(a\) for which \(a+ i  S/2\) is a pole of
\(g\). 

Hence
$\nu=\sum_k A_k\delta_{a_k}$, where $A_k>0$ and $\delta_a$
is the unit point mass at $a$. The sum may at this stage be infinite.
An atom $A_k>0$ at $a_k$ gives
\begin{equation}\label{fr:eq:gresidue}
 \Res_{z=z_k}g(z)=\frac{A_k}{\beta} \qquad \text{with } z_k=a_k+ i  S/2.
\end{equation}
Next we want to show that there can only be finitely many atoms. 
For every atom $z_k=a_k+iS/2$ we define a meromorphic function
\begin{equation}
    F_k(w)=\frac{A_k}{\beta} h(z_k-w).
\end{equation}
The functions $F_k$ are linearly independent as can be seen by taking a residue at $z_k$. However, taking the residue in $z$ of \eqref{fr:eq:complex} at $z_k$, first for $w$
such that $g(w)$, $h(z_k-w)$, and the functions $v_\ell^\#(w)$
are finite, and then continuing meromorphically, gives
\begin{equation}\label{fr:eq:residuecolumns}
 \frac{A_k}{\beta}h(z_k-w)
 =\sum_{\ell=1}^{N}\bigl(\Res_{z=z_k}v_\ell(z)\bigr)v_\ell^\#(w).
\end{equation}
The functions $F_k$ therefore lie in an $N$-dimensional space. Hence, as they are linearly independent, there can be at most $N$ atoms.
\end{proof}

If the measure representing $g$ has at most $N$ atoms, then we immediately get
\begin{equation}\label{fr:eq:gfinite}
 g(x)=g_0+\sum_{k=1}^{n}A_k\tanh\!\bigl(\beta(x-a_k)\bigr),
 \qquad 1\leq n\leq N,\quad A_k>0.
\end{equation}
Note that if $\mathcal{F}$ is the Fourier transform, then $\mathcal{F}^* P \mathcal{F}=-Q$ and $\mathcal{F}^* Q \mathcal{F}=P$. Thus,
\begin{equation} \label{eq:commutator and fourier}
    \mathcal{F}^* C \mathcal{F}=i[f(-Q), g(P)] = i[g(P),-f(-Q)].
\end{equation}
Hence, the same conclusion also holds for $f$
\begin{equation}\label{fr:eq:ffinite}
 f(\xi)=f_0+\sum_{j=1}^{m}B_j
           \tanh\!\bigl(\alpha(\xi-\xi_j)\bigr),
 \qquad 1\leq m\leq N,\quad B_j>0,
\end{equation}
for some $\alpha>0$ and distinct real $\xi_j$.

With this we are ready to complete the proof of Theorem ~\ref{thm:finite}.

\begin{proof}[Proof of Theorem~\ref{thm:finite}]
\emph{Step 1: determination of the scaling parameters.}
It remains to compare \(\alpha\) with the parameter \(\beta=\pi/S\) already found for $g$. We already know that $f,g$ have the form \eqref{fr:eq:ffinite}, \eqref{fr:eq:gfinite}. Put $r=\pi/(2\alpha)$ and $p_j=2B_j/[f]$.
Then $p_j>0$, $\sum_jp_j=1$, and the Fourier identity
\begin{equation}\label{eq:logistic-transform}
 \int_\R e^{ i  t\xi}\frac\alpha2\sech^2(\alpha\xi)\,d\xi
 =\frac{r t}{\sinh(r t)},
 \qquad \alpha r=\frac\pi2,
\end{equation}
gives
\begin{equation}\label{fr:eq:Hfinite}
 H(t)=\frac{rt}{\sinh(rt)}\sum_{j=1}^{m}p_je^{ i \xi_jt},
 \qquad
 h(t)=\frac r{\sinh(rt)}\sum_{j=1}^{m}p_je^{ i \xi_jt}.
\end{equation}
These identities hold meromorphically by continuation from the real
axis. The nearest nonzero zeros of $\sinh(rt)$ are
$t=\pm2 i \alpha$. They cannot be canceled, since
\[
 \sum_{j=1}^{m}p_je^{ i \xi_j(\pm2 i \alpha)}
 =\sum_{j=1}^{m}p_je^{\mp2\alpha\xi_j}>0.
\]
Thus the distance from zero to the nearest nonzero pole in \eqref{fr:eq:S} is
$S=2\alpha$. Since $\beta=\pi/S$, this proves
$\alpha\beta=\pi/2$.

\emph{Step 2: the rank and the converse.}
We have obtained the forms asserted in Theorem~\ref{thm:finite}, with
$\alpha\beta=\pi/2$. To determine the rank and prove the converse at
the same time, consider any pair of these forms, with positive
coefficients and distinct translates. The kernel of the commutator of
\[
 f(\xi)=\tanh(\alpha(\xi-u)),\qquad
 g(x)=\tanh(\beta(x-v)),
\]
is given by \cite[Proposition~2.1]{HK},
\begin{equation}\label{eq:rank-one-kernel}
 C(f,g)(x,y)=\frac\beta\pi
 e^{ i  u(x-y)}\sech(\beta(x-v))\sech(\beta(y-v)).
\end{equation}
Hence, one obtains
\begin{equation}\label{fr:eq:finalkernel}
 C(x,y)=\frac\beta\pi
 \sum_{j=1}^{m}\sum_{k=1}^{n}B_jA_k\,
 u_{jk}(x)\overline{u_{jk}(y)},
 \qquad u_{jk}(x)=e^{ i \xi_jx}\sech\!\bigl(\beta(x-a_k)\bigr).
\end{equation}
All coefficients are positive and $u_{jk}\in L^2(\R)$.
To determine the rank, suppose $\sum_{j,k}d_{jk}u_{jk}=0$.
Real analyticity implies that this \(L^2\) relation holds everywhere
on the real axis, and the identity theorem then gives a meromorphic identity.
For fixed $k$, take residues at
\[
 z_{k,\ell}=a_k+ i  S(\ell+1/2),\qquad \ell\in\mathbb Z,
 \qquad S=\pi/\beta.
\]
Terms with a different translation parameter are holomorphic there. Dividing by
the common nonzero $\sech$ residue gives
\[
 \sum_{j=1}^{m}d_{jk}e^{ i \xi_ja_k}e^{-S\xi_j/2}
                         (e^{-S\xi_j})^\ell=0.
\]
Assume that there is some $d_{jk}\neq 0$ and let $j_0\in \{1, \dots, m\}$ be the index of the smallest $\xi_j$ such that $d_{jk}\neq 0$. Multiply by $e^{S\xi_{j_0} \ell}$ and consider $\ell\rightarrow \infty$ to reach the contradiction $d_{j_0 k}=0$. Thus, the $mn$ functions are linearly independent and \eqref{fr:eq:finalkernel} proves
$\rank C=mn$. It also proves the converse in
Theorem~\ref{thm:finite} directly.

\emph{Step 3: maximality of the strip half-widths.}
The inclusions $f\in K_\beta$ and $g\in K_\alpha$ follow directly
from Kato's representation \eqref{eq:kato}. These strip half-widths
are maximal: each real translate has a nonzero pole on the
corresponding boundary, while terms with different real translates
are holomorphic at that pole. See also Lemma \ref{lm:maximal Kr}.
\end{proof}

\section{Commutators of Kato pairs and approximation in trace norm}
\label{cl:section}

In this section we will give the proof of Theorem~\ref{thm:closure}.

The proof proceeds in three stages. First, the position and momentum
distributions identify the topology of the normalized symbols with
the trace-norm topology of their commutators. Second, they give
bounds on the admissible strip half-widths, which make it possible to
pass the Kato condition to a limit. Third, the rank-one formula
reduces approximation to approximation of two probability measures
by measures with finite support.

Throughout this section, \(\Pset\) denotes the space of normalized
positive pairs defined in Section~\ref{sec:introduction}. Its symbols
are continuous nondecreasing functions with limits zero and one at
the two ends of the real line. Put
\[
 \rho_{F,G}=2\pi C(F,G),\qquad
 \mathfrak C=\{\rho_{F,G}:(F,G)\in\Pset\}.
\]
Every operator in \(\mathfrak C\) is positive and has trace one.
We write \(\mathfrak C_{\mathrm{fin}}\) for its finite-rank members and
\(\mathfrak K\) for the members arising from Kato pairs.
For a nonzero positive commutator, the operator
\(C(f,g)/\Tr C(f,g)\) is unchanged by independent positive affine
changes of the two increasing symbols. The conditions on the limits
at infinity select one pair of symbols, which can be recovered from
the normalized operator.

\subsection{Probability distributions and convergence of commutators}

For a positive operator \(\rho\) of trace one, its momentum and position
probability measures assign to a Borel set $E\subset\R$ the numbers
\[
 \Tr\bigl(\rho\mathbf1_E(P)\bigr),\qquad
 \Tr\bigl(\rho\mathbf1_E(Q)\bigr),
\]
respectively. Here $\mathbf1_E(P)$ and $\mathbf1_E(Q)$ are the
corresponding spectral projections.
For the commutators considered here, the identities below identify
their densities with the derivatives of the normalized symbols.
They are the normalized form of
Froese--Herbst \cite[Proposition~4.2]{FH}; the position identity
follows from their momentum identity by conjugation with the Fourier transform.
For \((F,G)\in\Pset\), the functions \(p=F'\) and \(q=G'\) are
probability densities, and for every bounded Borel function \(a\),
\begin{equation}\label{cl:marginal-identities}
 \Tr\bigl(\rho_{F,G}a(P)\bigr)
   =\int_{\R}a(\xi)p(\xi)\,d\xi,
 \qquad
 \Tr\bigl(\rho_{F,G}a(Q)\bigr)
   =\int_{\R}a(x)q(x)\,dx.
\end{equation}
In particular,
\begin{equation}\label{cl:reconstruction}
 F(\xi)=\Tr\bigl(\rho_{F,G}\mathbf1_{(-\infty,\xi]}(P)\bigr),
 \qquad
 G(x)=\Tr\bigl(\rho_{F,G} \mathbf1_{(-\infty,x]}(Q)\bigr).
\end{equation}

Every positive operator \(\rho\) of trace one has momentum and position densities \(p_\rho,q_\rho\) in \(L^1(\R)\), i.e. $\mathrm{Tr}(\rho \mathbf1_E(P))=\int_E p_\rho(\xi) d\xi$ and similarly for $Q$. For two such operators \(\rho,\sigma\) and a bounded Borel function
\(a\), the inequality for the trace of a product gives
\[
 \left|\int_\R a(\xi)(p_\rho(\xi)-p_\sigma(\xi))\,d\xi\right|
 =\left|\Tr\bigl((\rho-\sigma)a(P)\bigr)\right|
 \le\|\rho-\sigma\|_{\mathfrak S_1}\|a\|_{L^\infty}.
\]
Taking the supremum over bounded Borel functions with
$\|a\|_{L^\infty}\le1$, and repeating the argument with $Q$, yields
\begin{equation}\label{cl:marginal-contraction}
 \|p_\rho-p_\sigma\|_{L^1}\le\|\rho-\sigma\|_{\mathfrak S_1},
 \qquad
 \|q_\rho-q_\sigma\|_{L^1}\le\|\rho-\sigma\|_{\mathfrak S_1}.
\end{equation}
Thus trace-norm convergence gives convergence of both the position
and momentum densities in \(L^1\).

The following proposition will allow us to freely switch between the normalized commutators $\mathfrak{C}$ and the normalized Kato pairs $\mathcal{P}$.

\begin{proposition}[Equivalent topologies and closedness of the set of commutators]
\label{cl:topologies}
The map \((\mathcal{P}, d_\infty) \rightarrow (\mathfrak{C}, \Vert \cdot \Vert_{\mathfrak{S}_1}), (F,G)\mapsto\rho_{F,G}\) is a homeomorphism. Furthermore, $\mathfrak{C}$ is closed in $\mathfrak{S}_1$.
\end{proposition}

\begin{proof}
To prove continuity of the function and its inverse, we define an auxiliary metric
\[
 d_1\bigl((F,G),(\widetilde F,\widetilde G)\bigr)
 =\|F'-\widetilde F'\|_{L^1}+\|G'-\widetilde G'\|_{L^1},
\]
which will help us to compare the different topologies
\begin{align}
 d_\infty\bigl((F,G),(\widetilde F,\widetilde G)\bigr)
 &\le\tfrac12d_1\bigl((F,G),(\widetilde F,\widetilde G)\bigr),
 \label{cl:metric-one}\\
 d_1\bigl((F,G),(\widetilde F,\widetilde G)\bigr)
 &\le2\|\rho_{F,G}-\rho_{\widetilde F,\widetilde G}\|_{\mathfrak S_1},
 \label{cl:metric-two}\\
 \|\rho_{F,G}-\rho_{\widetilde F,\widetilde G}\|
 &\le2\pi\,
 d_\infty\bigl((F,G),(\widetilde F,\widetilde G)\bigr).
 \label{cl:metric-three}
\end{align}
\emph{Step 1: comparison of the three distances.}
The integral of each derivative difference is zero. The primitive
vanishing at \(-\infty\) of such a function has supremum norm at most
half its \(L^1\) norm. This proves \eqref{cl:metric-one}.
The estimates \eqref{cl:marginal-contraction} for the two densities prove
\eqref{cl:metric-two}. To prove \eqref{cl:metric-three}, expand the
difference of the two commutators. Constants do not affect a
commutator, and \(\|F-1/2\|_{L^\infty},\|G-1/2\|_{L^\infty}\le1/2\).
The estimate \(\|[A,B]\|\le2\|A\|\|B\|\) therefore gives
\[
 \|C(F,G)-C(\widetilde F,\widetilde G)\|
 \le\|F-\widetilde F\|_{L^\infty}+\|G-\widetilde G\|_{L^\infty}.
\]
Multiplying by \(2\pi\) proves the claim.

\emph{Step 2: homeomorphism property.}
Injectivity readily follows from \eqref{cl:reconstruction} and by construction the map is surjective. By \eqref{cl:metric-one},\eqref{cl:metric-two} the inverse map is continuous. Finally, continuity of the map follows from \eqref{cl:metric-three} and the fact that operator norm convergence of positive trace class operators of constant trace implies convergence in trace norm, see \cite[Theorem 2.20]{simon1979trace}. 

\emph{Step 3: closedness of the set of commutators.}
Let \(\rho_n=\rho_{F_n,G_n}\to\rho\) in trace
norm. Positivity and trace one pass to \(\rho\). Its momentum and position
densities satisfy \(F_n'\to p_\rho\) and \(G_n'\to q_\rho\) in
\(L^1\), by \eqref{cl:marginal-contraction}. Set
\[
 F(\xi)=\int_{-\infty}^{\xi}p_\rho(t)\,dt,
 \qquad
 G(x)=\int_{-\infty}^{x}q_\rho(t)\,dt.
\]
These are continuous distribution functions, and \(F_n\to F\),
\(G_n\to G\) uniformly. Thus \eqref{cl:metric-three} shows that
\(\rho_n\to2\pi C(F,G)\) in operator norm. It follows that
\(\rho=2\pi C(F,G)\), so \((F,G)\in\Pset\) and
\(\rho\in\mathfrak C\).
\end{proof}

\subsection{The Kato condition is closed}

For \(r>0\), write
\[
 r^*=\frac{\pi}{2r},\qquad
 \Theta_r(t)=\frac{1+\tanh(r^*t)}2,
 \qquad
 \ell_r(t)=\Theta_r'(t)
 =\frac{\pi}{4r}\sech^2\!\left(\frac{\pi t}{2r}\right).
\]
Recall from \eqref{eq:kato} that a normalized symbol \(F\)
belongs to \(K_r\) exactly when
\(F=\Theta_r*\mu\) for a probability measure \(\mu\).
The characteristic function of \(\ell_r\) is
\begin{equation}\label{cl:logistic-characteristic}
 \Lambda_r(t)=\int_{\R}e^{itx}\ell_r(x)\,dx
 =\frac{rt}{\sinh(rt)},\qquad \Lambda_r(0)=1.
\end{equation}
This yields a convenient characterization when a symbol belongs to $K_r$.

\begin{lemma}[Kato's representation in Fourier variables]\label{cl:bochner}
Let \(F\) be an absolutely continuous distribution function and put
\(H_F(t)=\int_\mathbb{R} e^{it\xi}F'(\xi)\,d\xi\). Then
\begin{equation}\label{cl:bochner-test}
 F\in K_r
 \quad\Longleftrightarrow\quad
 \frac{H_F}{\Lambda_r}\text{ is positive definite on }\R.
\end{equation}
When this holds, the representing probability measure is unique and
has characteristic function \(H_F/\Lambda_r\).
\end{lemma}

\begin{proof}
If \(F=\Theta_r*\mu\), then \(F'=\ell_r*\mu\), so the quotient
is the characteristic function of \(\mu\). Conversely, the quotient
is continuous, since \(\Lambda_r\) never vanishes on \(\R\), and
its value at zero is one. If it is positive definite, Bochner's
theorem gives a probability measure \(\mu\) with that characteristic
function. Uniqueness of the Fourier transform yields \(F'=\ell_r*\mu\). Integrating
from \(-\infty\) gives \(F=\Theta_r*\mu\), and Kato's
representation theorem gives \(F\in K_r\). Uniqueness of the Fourier transform also
proves uniqueness of \(\mu\).
\end{proof}

We want to use the above characterization for convergent sequences of operators in \(\mathfrak K\). In order to do so,
we must first bound the chosen half-widths \(r\) and \(r^*=\pi/(2r)\) in a compact subset of \((0,\infty)\). The next estimate does this by comparing the probability assigned to a fixed interval by each of the two distributions with the largest possible value of its density.

\begin{lemma}[Bounds on the admissible strip half-widths]\label{cl:widths}
Fix a positive operator \(\rho\) of trace one, and choose \(L\ge1\) so
that
\[
 \Tr\bigl(\rho\mathbf1_{[-L,L]}(P)\bigr)>\frac34,
 \qquad
 \Tr\bigl(\rho\mathbf1_{[-L,L]}(Q)\bigr)>\frac34.
\]
If \(\sigma=\rho_{F,G}\in\mathfrak K\),
\(\|\sigma-\rho\|_{\mathfrak S_1}<1/4\), and
\(F\in K_r\), \(G\in K_{r^*}\), then
\begin{equation}\label{cl:width-interval}
 \frac1{2L}\le r\le\pi L.
\end{equation}
\end{lemma}

\begin{proof}
Differentiating under the integral sign in \eqref{eq:kato} yields
\begin{align*}
    F'(\xi)=\frac{\pi}{4r} \int_\mathbb{R} \mathrm{sech}^2\left(\frac{\pi}{2r}(\xi-x)\right) \mu(dx).
\end{align*}
Using $0\leq \mathrm{sech}^2\leq 1$ and $\mu(\mathbb{R})=1$ yield
\[
 0\le F'\le\frac{\pi}{4r},
 \qquad
 0\le G'\le\frac{\pi}{4r^*}=\frac r2.
\]
Consequently,
\[
 \frac12<\int_{-L}^{L}F'(x)dx
       \le\frac{\pi L}{2r},
 \qquad
 \frac12<\int_{-L}^{L}G'(x) dx\le Lr.
\]
These inequalities imply \eqref{cl:width-interval}.
\end{proof}

Both the position and momentum distributions are used. The density bound for \(F'\)
excludes \(r\to\infty\), since a fixed bounded interval must contain
more than half its mass. The density bound for \(G'\), at the
half-width \(r^*=\pi/(2r)\), excludes \(r\to0\) in the same way.

\begin{proposition}[Closedness of the set \(\mathfrak K\)]\label{cl:kato-closed}
The subset \(\mathfrak K\) is closed in
\(\mathfrak S_1\). Equivalently, the normalized Kato pairs form a
closed subset of \((\Pset, d_\infty)\).
\end{proposition}

\begin{proof}
Let \(\rho_n\in\mathfrak K\) converge in trace norm to
\(\rho\). Proposition~\ref{cl:topologies} places \(\rho\) in
\(\mathfrak C\), with normalized symbols \(F,G\). Choose strip
half-widths \(r_n\) and \(r_n^*=\pi/(2r_n)\) for the approximating
symbols \(F_n,G_n\).
Lemma~\ref{cl:widths} bounds \(r_n\) in a fixed compact subinterval
of \((0,\infty)\). After passage to a subsequence,
\[
 r_n\longrightarrow r>0,
 \qquad r_n^*\longrightarrow r^*=\frac{\pi}{2r}.
\]
The estimates \eqref{cl:marginal-contraction} give \(F_n'\to F'\)
and \(G_n'\to G'\)
in \(L^1\), hence uniform convergence of their characteristic
functions. For each fixed \(t\),
\[
 \frac{H_{F_n}(t)}{\Lambda_{r_n}(t)}
 \longrightarrow\frac{H_F(t)}{\Lambda_r(t)},
 \qquad
 \frac{H_{G_n}(t)}{\Lambda_{r_n^*}(t)}
 \longrightarrow\frac{H_G(t)}{\Lambda_{r^*}(t)}.
\]
By Lemma~\ref{cl:bochner} both approximating quotients are positive definite. Positive definiteness is preserved under pointwise convergence. Hence, $H_F/\Lambda_r$ and $H_G/\Lambda_{r^*}$ are positive definite. Applying Lemma~\ref{cl:bochner} again yields $F\in K_r$ and $G\in K_{r^*}$.
\end{proof}

\subsection{Approximation by measures of finite support}

In this section we finally give the proof of Theorem~\ref{thm:closure}. For \(r>0\) and probability measures \(\mu,\nu\), let
\[
 F(\xi)=\int_{\R}\Theta_r(\xi-u)\,d\mu(u),
 \qquad
 G(x)=\int_{\R}\Theta_{r^*}(x-v)\,\nu(dv),
\]
and define unit vectors
\[
 \psi_{r;u,v}(x)
 =\sqrt{\frac r2}\,e^{iux}\sech(r(x-v)).
\]
Thus, from \eqref{eq:rank-one-kernel} we get
\begin{equation}\label{cl:rank-one-mixture}
 \rho_{F,G}
 = \int_{\R^2}\proj{\psi_{r;u,v}}\,d\mu(u)\,\nu(dv).
\end{equation}
To approximate \eqref{cl:rank-one-mixture} by finite sums, we discretize the parameters \(u\) and \(v\) in the integrand. Keeping the product measure \(\mu\otimes\nu\) fixed allows us to deduce convergence in trace norm by the dominated convergence theorem.

\begin{proposition}
\label{cl:atomic-approximation}
Every \(\rho\in\mathfrak K\) is a trace-norm limit of
normalized positive finite-rank commutators. The approximating Kato
pairs can use the same two strip half-widths \(r\) and
\(r^*=\pi/(2r)\) as the original pair.
\end{proposition}

\begin{proof}
Write \(\rho\) as in \eqref{cl:rank-one-mixture}. Choose measurable
finite-range maps \(T_n:\R\to\R\) such that \(T_n(t)\to t\) for
every \(t\). For example, first replace \(t\) by
\(\max\{-n,\min\{t,n\}\}\), and then choose the largest point of
the lattice \(n^{-1}\mathbb Z\) not exceeding that value. Define the image measures $\mu_n,\nu_n$ by
\[
 \mu_n(E)=\mu(T_n^{-1}(E)),\qquad
 \nu_n(E)=\nu(T_n^{-1}(E))
 \quad\text{for every Borel set }E\subset\R.
\]
These measures have finite support because $T_n$ has finite range.
Use them in the symbol formulas above. The resulting
operators \(\rho_n\)
are normalized positive finite-rank commutators, and
\[
 \|\rho_n-\rho\|_{\mathfrak S_1}
 \le \int_{\mathbb{R}} \int_\mathbb{R}
 \bigl\|\proj{\psi_{r;T_n(u),T_n(v)}}
             -\proj{\psi_{r;u,v}}\bigr\|_{\mathfrak S_1}
 \,d\mu(u)\,\nu(dv).
\]
For unit vectors \(\varphi,\psi\),
\[
 \|\proj{\varphi}-\proj{\psi}\|_{\mathfrak S_1}
 \le2\|\varphi-\psi\|_{L^2},
 \qquad
 \|\proj{\varphi}-\proj{\psi}\|_{\mathfrak S_1}\le2.
\]
For every $\varphi\in L^2(\R)$, the maps
$v\mapsto\varphi(\,\cdot-v)$ and
$u\mapsto e^{ i  u\cdot}\varphi$ are continuous in $L^2$.
These continuity statements make the integrand
tend to zero pointwise. Dominated convergence proves the assertion.
\end{proof}
We now have all the relevant tools available to prove Theorem~\ref{thm:closure}.

\begin{proof}[Proof of Theorem~\ref{thm:closure}]
The finite-rank classification, Theorem~\ref{thm:finite}, gives
\(\mathfrak C_{\mathrm{fin}}\subset\mathfrak K\).
The latter set is trace-norm closed by
Proposition~\ref{cl:kato-closed}. Conversely,
Proposition~\ref{cl:atomic-approximation} approximates every operator in \(\mathfrak K\)
by elements of \(\mathfrak C_{\mathrm{fin}}\). Thus
\begin{equation}\label{cl:closure-identity}
 \overline{\mathfrak C_{\mathrm{fin}}}^{\,\|\cdot\|_{\mathfrak S_1}}
 =\mathfrak K.
\end{equation}
By Proposition~\ref{cl:topologies}, the corresponding normalized Kato
pairs are also exactly the closure of the normalized finite-rank
positive pairs in the topology of uniform convergence, or in the
\(L^1\) topology of their derivatives.

Finally, for unnormalized symbols one applies
the result to \(\rho=C(f,g)/\Tr C(f,g)\). Multiplication of all
approximants by the fixed number \(\Tr C(f,g)\) gives an equivalent
trace-norm approximation statement for \(C(f,g)\) itself.
Conversely, if positive finite-rank commutators \(C_n\) converge
in trace norm to \(C(f,g)\ne0\), then
\(\Tr C_n\to\Tr C(f,g)>0\). The operators \(C_n/\Tr C_n\) converge in trace norm to
\(C(f,g)/\Tr C(f,g)\). The normalized conclusion therefore
applies to every such approximating sequence.
\end{proof}

\Needspace{24\baselineskip}
\section{Continuous differentiability and integral representations}
\label{c1:section}

Let \(f,g\in L^\infty(\R;\R)\) satisfy \(0\ne C(f,g)\ge0\) as in
Theorem~\ref{thm:c1}. By Herbst and Kriete
\cite[Theorems~1.3 and~1.5]{HK}, we may change both signs if necessary
and choose continuous, strictly increasing representatives of \(f\)
and \(g\). Froese and Herbst \cite[Theorem~1.1 and Corollary~2.7]{FH}
proved that these representatives are absolutely continuous, with
\(f',g'\in L^1(\R)\) and \(f',g'>0\) almost everywhere.

We first prove that \(g'\) has a continuous representative. Put
\begin{equation}\label{c1:eq:mu}
 q=g',\qquad \int_\R q(y)\,dy=[g],\qquad
 \mu(d\xi)=\frac{f'(\xi)}{[f]}\,d\xi .
\end{equation}
Thus \(\mu\) is a probability measure. With the Poisson kernel
\(p_r(y)=r/(\pi(y^2+r^2))\), \(r>0\), set
\begin{equation}\label{c1:eq:U}
 U_r(x)=\pi(p_r*q)(x)
       =\int_\R q(y)\frac{r}{(y-x)^2+r^2}\,dy .
\end{equation}
Each \(U_r\) belongs to \(C_0(\R)\). Since \(U_r/\pi\to q\) at every
Lebesgue point of \(q\), it suffices to prove uniform convergence
as \(r\downarrow0\).

In Section~\ref{c1:quadratic-form} we express the quadratic form of
\(C(f,g)\) as an average with respect to \(\mu\) and relate it to the Poisson kernel. In Section~\ref{c1:scales}
we use the previously established relation to bound
\(r^2|\partial_r^2U_r(x)|\) in terms of \(U_r(x)\) with a small prefactor. Via a Gronwall argument we deduce uniform convergence in Section~\ref{c1:completion} and complete the proof of Theorem~\ref{thm:c1}.
Finally, in Section~\ref{c1:representation} we prove uniform convergence
of the eigenfunction expansions of the commutator kernel and the two
densities.

\subsection{The quadratic form of the commutator}
\label{c1:quadratic-form}

Let
\(\Pi_\pm=\mathbf1_{(0,\infty)}(\pm P)\) and
\((M_\xi v)(y)=e^{ i \xi y}v(y)\). For \(v\in L^2(\R)\) put
\begin{equation}\label{c1:eq:projection-form}
 \Qform_g(v)=2\pi\langle v, i [\Pi_+,g(Q)]v\rangle
   =-4\pi\operatorname{Im}\int_\R
        g(y)\overline{v(y)}(\Pi_-v)(y)\,dy .
\end{equation}
The second equality follows from \(\Pi_+=I-\Pi_-\).
In \cite[Lemma 5.1]{HK} the following simple identity $i[f, g*\phi]=\int_\mathbb{R} e^{i P a} i[f,g] e^{-iPa} \phi(a) da$ was used. Formally, if we set $\phi=\mu$ and replace $g$ by $1_{(0,\infty)}$ we obtain
\begin{equation}\label{c1:eq:spectral-average}
 0\le\frac{2\pi}{[f]}\langle v,C(f,g)v\rangle
     =\int_\R\Qform_g(M_{-\xi}v)\,\mu(d\xi).
\end{equation}
More rigorously, \(M_\xi\Pi_+M_\xi^*=\mathbf1_{(\xi,\infty)}(P)\), so absolute
continuity of \(f\) and the spectral theorem give
\[
 f(P)=f(-\infty)I+[f]\int_\R M_\xi\Pi_+M_\xi^*\,\mu(d\xi)
\]
in the strong operator sense. 
Taking the commutator with \(g(Q)\)
gives \eqref{c1:eq:spectral-average}, since \(M_\xi\) commutes with
\(g(Q)\).

For real \(v\) we have \(v=\Pi_-v+\overline{\Pi_-v}\). The term
\(g|\Pi_-v|^2\) is real, so \eqref{c1:eq:projection-form} becomes
\begin{equation}\label{c1:eq:real-form}
 \Qform_g(v)=-4\pi\operatorname{Im}\int_\R g(y)(\Pi_-v)(y)^2\,dy .
\end{equation}

We now rewrite $U_r$ in such a way that we can relate it to the quadratic form $\mathcal{Q}_g$. For this fix \(x\in\R\) and \(r>0\). Note that
\[
 D(y)=\frac{1}{r+ i (y-x)},
     \qquad
 \operatorname{Re}D=\pi p_r(\cdot-x).
\]
One readily computes
\begin{equation} \label{eq:integral D}
    D(y)=\int_0^\infty e^{-rt} e^{-it(y-x)}dt, \qquad D(y)^2=\int_0^\infty t e^{-rt}e^{- i  t(y-x)}\,dt
\end{equation}
By the first identity we know that $\Pi_-D=D$ and $\Pi_- (\overline{D}) =0$. Hence, \(\Pi_-(\pi p_r(\cdot-x))=\Pi_-((D+\overline{D})/2)=D/2\).
Using \(\partial_yD=- i  D^2\) and integrating by parts, we obtain
\[
 \Qform_g\bigl(\pi p_r(\cdot-x)\bigr)
 =-\pi\operatorname{Im}\int_\R g(y)D(y)^2\,dy
 =\pi\operatorname{Re}\int_\R q(y)D(y)\,dy
 =\pi U_r(x).
\]
On the other hand, \(\partial_rD=-D^2\), whence
\begin{equation} \label{eq: aux U}
 \partial_r^2U_r(x)
 =2\operatorname{Re}\int_\R q(y)D(y)^3\,dy.
\end{equation}
We want to express $\partial_r^2 U_r$ in terms of $\mathcal{Q}_g$ as well. Since $q=g'$ and $\partial_y D^3=-3iD^4$, integration by parts in \eqref{eq: aux U} gives
\begin{equation} \label{c1:eq:second-derivative}
    \partial_r^2 U_r(x)
    = -6\operatorname{Im}\int_{\mathbb R} g(y)D(y)^4\,dy.
\end{equation}
For \(\lambda\in\{1, i \}\), we define
\begin{equation}\label{c1:eq:test}
 v_\lambda(y)=r\operatorname{Re}\bigl(\lambda D(y)^2\bigr).
\end{equation}
We will show in \eqref{c1:eq:unmodulated-form} that $\mathcal{Q}_g(v_\lambda)=\lambda^2 \frac{\pi r^2}{6} \partial_r^2 U_r$. Hence, if we knew that $\mathcal{Q}_g$ was pointwise positive, we would get $\partial_r^2 U_r=0$. However, we only know that the averaged modulated form in \eqref{c1:eq:spectral-average} is nonnegative. Therefore, we now bound the difference between the modulated quadratic form and the unmodulated one.

\begin{lemma}\label{c1:lem:tests}
For \(\lambda\in\{1, i \}\) we have
\begin{equation}\label{c1:eq:unmodulated-form}
 \Qform_g(v_\lambda)=\lambda^2\frac{\pi r^2}{6}\partial_r^2U_r(x).
\end{equation}
Moreover, for every \(\xi\in\R\),
\begin{equation}\label{c1:eq:modulation-bound}
\left|\Qform_g(M_\xi v_\lambda)
       -e^{-r|\xi|}\Qform_g(v_\lambda)\right|
 \le 4\pi r|\xi|e^{-r|\xi|}U_r(x).
\end{equation}
\end{lemma}

\begin{proof}

The second identity in \eqref{eq:integral D} gives \(\Pi_-v_\lambda=\lambda rD^2/2\). Since $v_\lambda$ is real and $\lambda^2 \in \{-1,1\}$, \eqref{c1:eq:real-form} and \eqref{c1:eq:second-derivative} imply \eqref{c1:eq:unmodulated-form}.

Suppose first that \(\xi\ge0\). Multiplication by \(e^{ i \xi y}\)
shifts the frequency \(-t\) to \(\xi-t\). Thus only \(t>\xi\)
contributes to the negative frequencies, and the conjugate of
\(D^2\) makes no contribution. Changing variables \(u=t-\xi\) and the first identity in \eqref{eq:integral D} gives
\begin{align}
 (\Pi_-M_\xi v_\lambda)(y)
 &=\frac{\lambda r}{2}e^{ i \xi x}
    \int_\xi^\infty t e^{-rt}e^{- i (t-\xi)(y-x)}\,dt \notag\\
 &=\frac{\lambda r}{2}e^{ i \xi x-r\xi}
     \bigl(D(y)^2+\xi D(y)\bigr).
 \label{c1:eq:explicit-projection}
\end{align}
By \eqref{c1:eq:explicit-projection}, \(|e^{- i \xi(y-x)}-1|\le\xi|y-x|\)
and \(|y-x||D(y)|\le1\) give
\begin{align*}
 &\left|e^{- i \xi y}(\Pi_-M_\xi v_\lambda)(y)
        -e^{-r\xi}(\Pi_-v_\lambda)(y)\right|\\
 &\qquad\le\frac{r\xi}{2}e^{-r\xi}
      \bigl(|y-x||D(y)|^2+|D(y)|\bigr)
 \le r\xi e^{-r\xi}|D(y)|.
\end{align*}
We may subtract \(g(x)\) from \(g\) in \eqref{c1:eq:projection-form},
since constants commute with \(\Pi_+\). As
\(|v_\lambda(y)|\le r|D(y)|^2\), it follows that
\begin{align*}
 &\left|\Qform_g(M_\xi v_\lambda)-e^{-r\xi}\Qform_g(v_\lambda)\right|\le 4\pi r\xi e^{-r\xi}
       \int_\R |g(y)-g(x)|\frac{r}{((y-x)^2+r^2)^{3/2}}\,dy .
\end{align*}
We now use monotonicity. Writing \(|g(y)-g(x)|\) as the integral of
\(q\) between \(x\) and \(y\) and applying Tonelli's theorem, we get
\begin{align*}
 \int_\R |g(y)-g(x)|\frac{r\,dy}{((y-x)^2+r^2)^{3/2}}
 &=\int_\R q(z)\int_{|z-x|}^\infty
                    \frac{r\,dt}{(t^2+r^2)^{3/2}}\,dz\\
 &=\int_\R \frac{q(z)}{r}
      \left(1-\frac{|z-x|}{\sqrt{(z-x)^2+r^2}}\right)dz\\
 &\le \int_\R q(z)\frac{r}{(z-x)^2+r^2}\,dz=U_r(x).
\end{align*}
Here we used \(1-a\le1-a^2\) for \(0\le a\le1\).
This proves \eqref{c1:eq:modulation-bound} for \(\xi\ge0\).

Finally, complex conjugation interchanges \(\Pi_+\) and \(\Pi_-\)
and takes \( i \) to \(- i \). It therefore commutes with
\( i [\Pi_+,g(Q)]\). As \(v_\lambda\) is real,
\(\Qform_g(M_{-\xi}v_\lambda)=\Qform_g(M_\xi v_\lambda)\), which
proves the estimate for negative \(\xi\) as well.
\end{proof}

\subsection{A two-sided estimate for the second derivative}
\label{c1:scales}

We are now going to estimate $r^2\vert \partial_r^2 U_r\vert$ in terms of $U_r$ times a small prefactor. For $r>0$ we set
\begin{equation}\label{c1:eq:AB}
 A_r=\int_\R e^{-r|\xi|}\,\mu(d\xi),\qquad
 B_r=\int_\R r|\xi|e^{-r|\xi|}\,\mu(d\xi),\qquad
 \varepsilon(r)=\frac{B_r}{A_r}.
\end{equation}
Both integrands are bounded, and \(A_r>0\).

\begin{proposition}\label{c1:prop:scale-estimate}
For every \(x\in\R\) and \(r>0\),
\begin{equation}\label{c1:eq:scale-estimate}
 r^2\bigl|\partial_r^2U_r(x)\bigr|\le24\varepsilon(r)U_r(x).
\end{equation}
Moreover, for every \(R>0\),
\begin{equation}\label{c1:eq:integrable-error}
 \int_0^R\varepsilon(r)\,\frac{dr}{r}=-\log A_R<\infty .
\end{equation}
\end{proposition}

\begin{proof}
Taking \(v=v_\lambda\) in \eqref{c1:eq:spectral-average} and using
Lemma~\ref{c1:lem:tests}, we obtain
\begin{align*}
 0&\le\int_\R\Qform_g(M_{-\xi}v_\lambda)\,\mu(d\xi)\\
  &\le A_r\Qform_g(v_\lambda)+4\pi B_rU_r(x)\\
  &=\lambda^2\frac{\pi}{6}A_r r^2\partial_r^2U_r(x)+4\pi B_rU_r(x).
\end{align*}
Dividing by \(\pi A_r/6\) gives the lower bound in
\eqref{c1:eq:scale-estimate} for \(\lambda=1\) and the upper bound for
\(\lambda= i \).

For \(r>0\), differentiation under the integral gives \(B_r=-rA_r'\).
By dominated convergence \(A_r\to1\) as \(r\downarrow0\). Thus
\[
 \int_0^R\varepsilon(r)\,\frac{dr}{r}
 =-\int_0^R\frac{A_r'}{A_r}\,dr=-\log A_R .
 \qedhere
\]
\end{proof}

\subsection{Proof of Theorem~\ref{thm:c1}}
\label{c1:completion}

We first use Proposition~\ref{c1:prop:scale-estimate} to prove that
the Poisson integrals converge uniformly.

\begin{lemma}\label{c1:prop:continuous-density}
There is a representative \(\widetilde q\in C_0(\R)\) of \(q\) such that
\(U_r/\pi\to\widetilde q\) uniformly as \(r\downarrow0\).
\end{lemma}

\begin{proof}
Fix \(R>0\) and \(x\in\R\). Taylor's formula with integral remainder
for the function \(s\mapsto U_s(x)\) about \(s=R\) gives, for
\(0<r\le R\),
\begin{equation}\label{c1:eq:taylor}
 U_r(x)=U_R(x)-(R-r)\partial_R U_R(x)
       +\int_r^R(s-r)\partial_s^2U_s(x)\,ds .
\end{equation}
We use this identity twice, first to bound \(U_r\) independently of
\(r\) and \(x\), then to pass to the limit as \(r\downarrow0\).

Since
\[
 \left|r\partial_r\frac{r}{z^2+r^2}\right|
 =\frac{r|z^2-r^2|}{(z^2+r^2)^2}
 \le\frac{r}{z^2+r^2},
\]
we have \(R|\partial_R U_R(x)|\le U_R(x)\le[g]/R\).
Using \eqref{c1:eq:scale-estimate} in Taylor's formula
\eqref{c1:eq:taylor} and estimating \(s-r\le s\), we find
\[
 0\le U_r(x)\le\frac{2[g]}R
      +24\int_r^R\varepsilon(s)U_s(x)\,\frac{ds}{s}.
\]

Gronwall's inequality, applied backwards from \(R\), gives
\begin{equation} \label{c1:eq:uniform-bound}
    U_r(x)\le\frac{2[g]}R
 \exp\left(24\int_r^R\varepsilon(s)\,\frac{ds}{s}\right)
 \le\frac{2[g]}R A_R^{-24}
\end{equation}
by \eqref{c1:eq:integrable-error}. This proves \eqref{c1:eq:uniform-bound}.

We can now estimate the remainder in \eqref{c1:eq:taylor} uniformly
in \(x\). By \eqref{c1:eq:scale-estimate}, \eqref{c1:eq:integrable-error}
and \eqref{c1:eq:uniform-bound},
\begin{equation}\label{c1:eq:integrated-curvature}
 \int_0^R s\|\partial_s^2U_s\|_{L^\infty}\,ds
 \le \frac{48[g]}{R}A_R^{-24}\int_0^R\varepsilon(s)\,\frac{ds}{s}
 =\frac{48[g]}{R}A_R^{-24} (-\log A_R)<\infty .
\end{equation}
In particular, the integral in
\[
 V:=U_R-R\partial_R U_R+\int_0^R s\partial_s^2U_s\,ds
\]
converges uniformly. Since \(s-(s-r)_+=\min\{r,s\}\), Taylor's
formula \eqref{c1:eq:taylor} gives
\[
 \|U_r-V\|_{L^\infty}
 \le r\|\partial_R U_R\|_{L^\infty}
    +\int_0^R\min\{r,s\}\|\partial_s^2U_s\|_{L^\infty}\,ds .
\]
The right hand side tends to zero by dominated convergence.
Thus \(V\in C_0(\R)\) as a uniform limit of functions in \(C_0(\R)\).
Since \(U_r/\pi\to q\) almost everywhere, we may take
\(\widetilde q=V/\pi\).
\end{proof}

We are now ready to complete the proof of Theorem~\ref{thm:c1}.

\begin{proof}[Proof of Theorem~\ref{thm:c1}]
Absolute continuity of $g$ and Lemma~\ref{c1:prop:continuous-density} now give
\[
 g(x)-g(a)=\int_a^x\widetilde q(y)\,dy,\qquad a,x\in\R .
\]
Thus \(g\in C^1(\R)\) and \(g'=\widetilde q\) everywhere. We henceforth
write \(q\) for this continuous representative.

It remains to show that \(q\) has no zeros. This follows from the proof of \cite[Lemma 10.2]{HK} which is stated under slightly stronger assumptions. We recall the proof for the reader's convenience.

Let \(H(t)=\int_\R e^{ i  t\xi}\,\mu(d\xi)\). By
\cite[Lemma~5.1]{HK} the operator \(C(f,g)\) has integral kernel
\begin{equation} \label{eq: def K and D}
 K(x,y)=\frac{[f]}{2\pi}H(x-y)D_g(x,y),\qquad
 D_g(x,y)=
 \begin{cases}
  \dfrac{g(x)-g(y)}{x-y},&x\ne y,\\[4pt]
  q(x),&x=y .
 \end{cases}
\end{equation}
The kernel is continuous, since \(D_g(x,y)=\int_0^1q(y+t(x-y))\,dt\).
Consequently the matrix \((K(x_j,x_k))_{j,k=1}^2\) is positive
semidefinite for every \(x_1,x_2\in\R\). Indeed, apply positivity of
\(C(f,g)\) to linear combinations of two smooth approximate identities
centered at \(x_1\) and \(x_2\) and pass to the limit. Taking the determinant and using \(H(0)=1\) gives
\begin{equation}\label{c1:eq:two-point}
 |H(x-y)D_g(x,y)|^2\le q(x)q(y).
\end{equation}
If \(q(x_0)=0\), then
\eqref{c1:eq:two-point} forces \(g(y)=g(x_0)\) for all \(y\) near
\(x_0\), since \(H\) is nonzero near the origin. This contradicts
strict monotonicity. Thus \(g'(x)>0\) for every \(x\). The same conclusions hold true for $f$, as one can interchange the role of $f$ and $g$ by conjugating with the Fourier transform \eqref{eq:commutator and fourier}.
\end{proof}

\subsection{Uniform convergence of the kernel and density series}
\label{c1:representation}

Froese and Herbst \cite[Section~2, in particular Theorem~2.6]{FH}
express the derivatives of the normalized symbols in terms of the
eigenfunctions of the commutator almost everywhere. Theorem~\ref{thm:c1} allows us to apply Mercer's theorem in the form given by Buescu--Paix\~ao--Garcia--Lourtie
\cite[Theorem~3.4]{BPGL} to obtain pointwise identities and uniform convergence. 
Their proof relies on Novitskii's extension
of Mercer's theorem to unbounded intervals \cite[Theorem~1]{novitskii1984representation}. The same conclusions can also be obtained by a minor modification of the earlier argument of Cambanis \cite{cambanis1973representation}. 

\begin{corollary}\label{c1:gram}
Let \((F,G)\in\Pset\), and set
\[
 \rho=2\pi C(F,G),\qquad p=F',\qquad q=G'.
\]
Then \(p,q\in C_0(\R)\cap L^1(\R)\) are strictly positive probability
densities. Write
\[
 H_p(t)=\int_\R e^{ i  t\xi}p(\xi)\,d\xi,\qquad
 H_q(t)=\int_\R e^{ i  tx}q(x)\,dx .
\]
The operators \(\rho\) and \(\mathcal F\rho\mathcal F^{-1}\) have
continuous integral kernels given by
\begin{align}
 \rho(x,y)&=H_p(x-y)\frac{G(x)-G(y)}{x-y},
 \label{c1:position-kernel}\\
 (\mathcal F\rho\mathcal F^{-1})(\xi,\eta)
 &=H_q(\eta-\xi)\frac{F(\xi)-F(\eta)}{\xi-\eta}.
 \label{c1:momentum-kernel}
\end{align}
On the diagonal these kernels take the values \(q(x)\) and \(p(\xi)\),
respectively.
Let \(\rho=\sum_j\lambda_j\proj{\psi_j}\) be a spectral decomposition
over the positive eigenvalues, with orthonormal eigenfunctions
\(\psi_j\). Then \(\psi_j\) and \(\mathcal F\psi_j\) have representatives
in \(C_0(\R)\). For these representatives,
\begin{align}
 q(x)&=\sum_j\lambda_j|\psi_j(x)|^2,
 &p(\xi)&=\sum_j\lambda_j|(\mathcal F\psi_j)(\xi)|^2,
 \label{c1:density-sums}\\
 \rho(x,y)&=\sum_j\lambda_j\psi_j(x)\overline{\psi_j(y)}.
 \label{c1:gram-sum}
\end{align}
The density series converge uniformly on \(\R\), and the kernel series
converges absolutely and uniformly on \(\R^2\). In particular,
\begin{align}
 G(x)&=\int_{-\infty}^x\sum_j\lambda_j|\psi_j(t)|^2\,dt,
 \label{c1:G-representation}\\
 F(\xi)&=\int_{-\infty}^\xi
              \sum_j\lambda_j|(\mathcal F\psi_j)(t)|^2\,dt.
 \label{c1:F-representation}
\end{align}
For every bounded Borel function \(a\),
\begin{equation}\label{c1:marginals}
 \Tr(\rho a(Q))=\int_\R a(x)q(x)\,dx,\qquad
 \Tr(\rho a(P))=\int_\R a(\xi)p(\xi)\,d\xi .
\end{equation}
\end{corollary}

\begin{proof}
As observed in Section~\ref{cl:section}, \(\Tr\rho=1\). Hence
Theorem~\ref{thm:c1} applies to \((F,G)\) and gives the asserted
regularity and strict positivity of \(p\) and \(q\). Both have integral
one by normalization. Equation~\eqref{c1:position-kernel} follows from
\cite[Lemma~5.1]{HK}. By \eqref{eq:commutator and fourier},
\[
 \mathcal F\rho\mathcal F^{-1}=2\pi C(1-G(-\,\cdot),F).
\]
The derivative of the first symbol is \(q(-\,\cdot)\), whose
characteristic function is \(H_q(-\,\cdot)\). This gives
\eqref{c1:momentum-kernel}. Both divided differences extend
continuously across the diagonal by Theorem~\ref{thm:c1}.

The continuous kernel of the positive trace class operator \(\rho\)
is square integrable and its diagonal \(q\) belongs to
\(C_0(\R)\cap L^1(\R)\). Thus \cite[Theorem~3.4]{BPGL} gives
\(C_0\) representatives of the eigenfunctions and the absolutely
and uniformly convergent expansion \eqref{c1:gram-sum}. Restricting
to the diagonal gives the first identity in \eqref{c1:density-sums}
with uniform convergence. Applying the same theorem to
\(\mathcal F\rho\mathcal F^{-1}\), whose diagonal is \(p\), gives
\(C_0\) representatives of the Fourier transforms and the second
identity in \eqref{c1:density-sums}.

Integration now yields \eqref{c1:G-representation} and
\eqref{c1:F-representation}, since \(F(-\infty)=G(-\infty)=0\).
The trace identities \eqref{c1:marginals} were obtained in
\eqref{cl:marginal-identities} from \cite[Proposition~4.2]{FH}.
\end{proof}

For the original symbols, \eqref{intro:normalization} gives
\[
 g(x)=g(-\infty)+[g]\int_{-\infty}^x q(t)\,dt,\qquad
 f(\xi)=f(-\infty)+[f]\int_{-\infty}^\xi p(t)\,dt .
\]
The same formulas hold for decreasing symbols by changing both signs.

\section{Generic failure of H\"older continuity of the derivatives}
\label{c2:sec:seed}

In this section we prove Theorem~\ref{thm:generic}, i.e.
we prove that on a dense \(G_\delta\) subset of \(\Pset\) neither
\(F'\) nor \(G'\) is H\"older continuous of any positive order on
any nonempty open interval. The main point is to construct, for
each \(0<\alpha<1\), a positive pair for which
\[
 G_*'(x)=\frac{1}{Z_\alpha p(x)^2},\qquad
 p(x)=1+|x|+|x|^\alpha,\qquad
 Z_\alpha=\int_\R\frac{dt}{p(t)^2}.
\]
Indeed, \(G_*'(0)-G_*'(h)\) is of order \(|h|^\alpha\).
To rule out H\"older continuity of order \(\beta\) on a given
interval we choose \(\alpha<\beta\) and translate the singularity
to a point of that interval.

The choice of the first symbol is important. By evenness of \(G_*'\), as \(h\downarrow0\), we get for the divided difference \eqref{eq: def K and D}
\begin{equation}\label{c2:eq:two-point}
 \frac{D_{G_*}(-h,h)}{G_*'(h)}
 =\int_0^1\left(\frac{1+h+h^\alpha}
                       {1+th+t^\alpha h^\alpha}\right)^2\,dt
 =1+\frac{2\alpha}{1+\alpha}h^\alpha+o(h^\alpha).
\end{equation}
By the necessary condition \eqref{c1:eq:two-point}, the
characteristic function \(H\) of \(F_*'\) must therefore satisfy
\[
 |H(2h)|\le \frac{G_*'(h)}{D_{G_*}(-h,h)}
 =1-\frac{2\alpha}{1+\alpha}h^\alpha+o(h^\alpha)
 \qquad(h\downarrow0).
\]
This suggests choosing \(F_*'\) to be the density of a symmetric
stable distribution with characteristic function
\(H(t)=e^{-\tau|t|^\alpha}\). We will show that this choice indeed
gives a positive pair for all sufficiently large \(\tau\).

\subsection{A positivity criterion}

We adapt the argument of Frank--Ivanisvili
\cite[Lemmas~6 and~8, Proposition~4 and Remark~10]{FI}.
For a bounded \(C^1\) function \(g\) with   \(g'>0\), put
\begin{equation}\label{c2:eq:normalized-log}
 L_g(x,y)=\log\frac{D_g(x,y)}{\sqrt{g'(x)g'(y)}},
 \qquad D_g(x,x)=g'(x).
\end{equation}
The function \(L_g\) is continuous and vanishes on the diagonal.
To prove positivity we shall write
\(\tau|x-y|^\alpha-L_g(x,y)\) as the square of a Hilbert space
distance and apply a theorem of Schoenberg \cite[Theorem 1]{Schoenberg} which tells us that exponentials of such functions are positive definite. For this purpose we express both terms as quadratic
forms and show that their difference induces a scalar product.

To obtain a candidate for the quadratic form corresponding to
\(L_g\), suppose for the moment that \(g\) is smooth. By symmetry
of \(L_g\) and the fact that it vanishes on the diagonal, the
fundamental theorem of calculus gives
\begin{equation} \label{eq: heuristic quadratic form}
    -\int_a^b\int_a^b \partial_x\partial_y L_g(x,y)\,dx\,dy
 =L_g(a,b)+L_g(b,a)=2L_g(a,b).
\end{equation}
Thus, the quadratic form with kernel
\(-\partial_x\partial_y L_g\), evaluated on the characteristic
function of \((a,b)\), gives precisely \(2L_g(a,b)\).
Lemma~\ref{c2:lem:rectangle} shows that this identity continues
to hold under the weaker regularity assumptions needed below.
For \(x\ne y\) let
\begin{equation}\label{c2:eq:B}
 B(x,y)=\frac1{(x-y)^2}
 -\frac{g'(x)g'(y)}{(g(x)-g(y))^2}.
\end{equation}

\begin{lemma}
\label{c2:lem:rectangle}
Let \(g\) be as above and suppose that
\(g\in C^3(\R\setminus S)\) for a finite set \(S\).
If \(B\in L^1_{\mathrm{loc}}(\R^2)\), then for every \(a<b\),
\begin{equation}\label{c2:eq:rectangle}
 \int_a^b\int_a^b B(x,y)\,dx\,dy=2L_g(a,b).
\end{equation}
\end{lemma}

\begin{proof}
For fixed \(s\notin S\), put
\[
 R(s,t)=\frac1{s-t}-\frac{g'(s)}{g(s)-g(t)}.
\]
The singularity at \(t=s\) is removable, with limit
\(-g''(s)/(2g'(s))\). The extension is continuously
differentiable near \(s\), and elsewhere differentiation requires
only \(g\in C^1\). Hence \(\partial_tR(s,t)=B(s,t)\), with
the diagonal value chosen by continuity, and
\[
 \int_a^b B(s,t)\,dt=R(s,b)-R(s,a)
 =\frac{d}{ds}
   \bigl[\log D_g(s,a)-\log D_g(s,b)\bigr]
\]
for \(a<s<b\), \(s\notin S\). The expression in brackets is
\(C^1\) throughout \((a,b)\), including points of \(S\).
Fubini's theorem and local integrability of \(B\) permit
integration in \(s\) and passage to the endpoints. The endpoint
values are
\(\log g'(a)-\log D_g(a,b)\) and
\(\log D_g(a,b)-\log g'(b)\), respectively. Their difference
is \(2L_g(a,b)\).
\end{proof}

We are working on the real linear span of the characteristic functions
of bounded intervals. For \(0<\alpha<1\) and \(u\) in this space, put
\begin{equation}\label{c2:eq:energy}
 \mathcal E_\alpha(u)=\frac{\alpha(1-\alpha)}4
  \int_{\R^2}\frac{|u(x)-u(y)|^2}{|x-y|^{2-\alpha}}\,dx\,dy.
\end{equation}
The normalization is
chosen so that for \(a<b\),
\begin{equation}\label{c2:eq:interval-energy}
 \mathcal E_\alpha(\mathbf1_{(a,b)})=(b-a)^\alpha.
\end{equation}
For \(0<\alpha<1\) and \(\tau>0\), let \(F_{\alpha,\tau}\) be the
distribution function with
characteristic function
\begin{equation}\label{c2:eq:characteristic}
 H_{\alpha,\tau}(t)=e^{-\tau|t|^\alpha}.
\end{equation}
We now show that under suitable bounds on the kernel $B$ one get positivity of the pair $(F_{\alpha, \tau},g)$.

\begin{proposition}\label{c2:prop:criterion}
Let \(g\) satisfy the assumptions of Lemma~\ref{c2:lem:rectangle}
with \(g'\in C_b(\R)\). Suppose that for some \(0<\alpha<1\)
and \(M<\infty\),
\begin{equation}\label{c2:eq:B-bound}
 |B(x,y)|\le M(|x|+|y|)^{\alpha-2}\qquad \text{for all } x\ne y.
\end{equation} 
Then \(C(F_{\alpha,\tau},g)\ge0\) for all sufficiently large
\(\tau\).
\end{proposition}

\begin{proof}
We first show that for every real compactly supported step function \(u\),
\begin{equation}\label{c2:eq:form-bound}
 |B[u]|\le C_\alpha M\mathcal E_\alpha(u),\qquad
 B[u]= \int_{\R^2}B(x,y)u(x)u(y)\,dx\,dy .
\end{equation}
Put \(s=(1-\alpha)/2\) and \(\varphi(x)=|x|^{-s}|u(x)|\).
Then \(\varphi\in L^2(\R)\) since \(s<1/2\). Using
\(2-\alpha=1+2s\) and \(|x|+|y|\ge\sqrt{|xy|}\) in
\eqref{c2:eq:B-bound}, we obtain
\begin{align*}
 |B[u]|
 &\le M \int_{\R^2}\frac{\varphi(x)\varphi(y)}{|x|+|y|}\,dx\,dy
 =M\int_\R\frac{dt}{1+|t|}\int_\R\varphi(x)\varphi(tx)\,dx\\
 &\le M\|\varphi\|_2^2\int_\R\frac{dt}{\sqrt{|t|}(1+|t|)}
 =2\pi M\|\varphi\|_2^2 .
\end{align*}
Here we substituted \(y=tx\) and used Cauchy--Schwarz together with
\(\|\varphi(t\,\cdot)\|_2=|t|^{-1/2}\|\varphi\|_2\) for \(t\ne0\).
The fractional Hardy inequality of Herbst
\cite[Theorem~2.5]{herbst1977spectral} gives
\[
 \|\varphi\|_2^2=\big\|\,|x|^{-s}u\big\|_2^2
 \le C_s\big\|\,|P|^s u\big\|_2^2=C'_\alpha\mathcal E_\alpha(u).
\]
The last equality and the fact that \(u\in \dot{H}^s(\R)\) follow by applying
Plancherel's theorem to \(u(\cdot+h)-u\) in \eqref{c2:eq:energy}, see
\cite[Chapter~V, pp.~139--140]{stein1970singular}.

Define $h_{x,y}=1_{(x,y)}$ if $x\leq y$ and as $1_{(y,x)}$ otherwise. By \eqref{c2:eq:rectangle} and
\eqref{c2:eq:interval-energy}, we get
\[
 q(h_{x,y})=\tau|x-y|^\alpha-L_g(x,y).
\]
Furthermore, it follows from \eqref{c2:eq:form-bound} that
\(q(u)=\tau\mathcal E_\alpha(u)-\tfrac12 B[u]\) is nonnegative for
\(\tau\ge C_\alpha M/2\). Thus, by \cite[Theorem 1]{Schoenberg} the function $e^{-q(h_{x,y})}$ is a positive definite function and hence the kernel
\begin{equation}\label{c2:eq:positive-kernel}
 H_{\alpha,\tau}(x-y)D_g(x,y)
 =\sqrt{g'(x)g'(y)}\,e^{-q(h_{x,y})}
\end{equation}
is also positive definite.

Let \(T\) be the integral operator with kernel \eqref{c2:eq:positive-kernel}.
Since \(|D_g(x,y)|\le\|g'\|_\infty\), Young's inequality gives
\(\|T\|\le\|g'\|_\infty\|H_{\alpha,\tau}\|_1<\infty\).
For \(v\in C_0^\infty(\R)\), continuity and positive definiteness of
the kernel imply that \(\langle v,Tv\rangle\ge0\).

Now \(F_{\alpha,\tau}'\) is a probability density and \(g'\in L^1(\R)\)
since \(g\) is bounded and increasing. Hence Kato's kernel formula
\cite[Proposition~2.2]{Kato}, in the normalization of
\eqref{c1:position-kernel}, gives
\[
 Tv=2\pi C(F_{\alpha,\tau},g)v,\qquad v\in C_0^\infty(\R).
\]
Since both operators are bounded, we conclude by density that
\(2\pi C(F_{\alpha,\tau},g)=T\ge0\).
\end{proof}

\subsection{Positive pairs with prescribed H\"older regularity}

In this section we use the positivity criterion developed in the previous section to construct for every $0<\alpha<1$ a normalized positive pair $(F_*, G_*)\in \mathcal{P}$ for which $G_*'$ is not $\beta$-Hölder continuous for any $\beta>\alpha$. 

\begin{proposition}\label{c2:prop:holder-seed}
Let \(0<\alpha<1\), \(p(x)=1+|x|+|x|^\alpha\), and put
\begin{equation}\label{c2:eq:holder-pair}
 F_*=F_{\alpha,\tau},\qquad
 G_*(x)=\frac1{Z_\alpha}\int_{-\infty}^x\frac{dt}{p(t)^2},
 \qquad Z_\alpha=\int_\R\frac{dt}{p(t)^2}.
\end{equation}
For all sufficiently large \(\tau\), \((F_*,G_*)\in\Pset\).
Moreover, \(G_*\in C^{1,\alpha}(\R)\) and
\(G_*\notin C^{1,\beta}(I)\) for every
\(\alpha<\beta\le1\) and every open interval \(I\) containing zero.
\end{proposition}

\begin{proof}
Since \(p(x)\ge1+|x|\), we have \(0<Z_\alpha<\infty\).
For \(|x-y|\le1\),
\[
 |p(x)^{-2}-p(y)^{-2}|
 \le2|p(x)-p(y)|\le4|x-y|^\alpha .
\]
This proves the H\"older bound since \(p^{-2}\) is bounded.
Expanding \(p(h)^{-2}\) at zero gives \begin{equation}\label{c2:eq:holder-cusp}
 G_*'(0)-G_*'(h)=\frac2{Z_\alpha}|h|^\alpha+o(|h|^\alpha)
 \qquad \text{as } h\to 0.
\end{equation}
In particular, \(G_*\notin C^{1,\beta}(I)\) for every
\(\alpha<\beta\le1\) and every open interval \(I\) containing zero.

It remains to verify \eqref{c2:eq:B-bound} for \(g=G_*\).
The constant \(Z_\alpha\) cancels in the definition \eqref{c2:eq:B} of the kernel $B$.

Our goal is to estimate the following quantity
\begin{align*}
     B(x,y)= \frac{1}{ (x-y)^2}- \frac{G_*'(x) G_*'(y)}{(G_*(x)-G_*(y))^2}  = \frac{1}{ (x-y)^2} - \frac{(p(x) p(y))^{-2}}{ \left(\displaystyle\int_y^x p(t)^{-2} dt\right)^2}.
\end{align*}
Write
\(s=|x|+|y|\), \(d=|x-y|>0\), and consider the change of variables
\[
 z_t=(1-t)x+ty,\qquad \ell_t=(1-t)p(x)+tp(y),\qquad 0\le t\le1 .
\]
We compute
\[
 A:=(x-y)^{-1}\int_y^x \frac{dt}{p(t)^2}=\int_0^1\frac{dt}{p(z_t)^2},\qquad
 A_0:=\int_0^1\frac{dt}{\ell_t^2}=\frac1{p(x)p(y)}.
\]
We need to prove that the following expression is bounded by $Md^2 s^{\alpha-2}$
\begin{equation}
    d^2 \vert B(x,y)\vert = \left( 1+\frac{A_0}{A}\right) \frac{\vert A-A_0\vert}{A}.
\end{equation}
Since \(p(z_t)\le2(1+|z_t|)\le2\ell_t\), we get \(A_0/A\le4\). Using again $p(z_t)\leq 2 \ell_t$ we get
\begin{align*}
    \vert A-A_0\vert \leq \int_0^1 \left\vert \frac{1}{p(z_t)^2}-\frac{1}{\ell_t^2} \right\vert dt
    =\int_0^1 \frac{1}{p(z_t)^2} \left( 1+\frac{p(z_t)}{\ell_t} \right) \left\vert 1-\frac{p(z_t)}{\ell_t} \right\vert dt
    \leq 3 A \sup_{0\leq t \leq 1} \left\vert 1-\frac{p(z_t)}{\ell_t} \right\vert.
\end{align*}
Hence
\begin{equation}\label{c2:eq:interpolation}
 d^2|B(x,y)|
 \le5\left|1-\frac{A_0}{A}\right|
 \le15\sup_{0\le t\le1}\left|1-\frac{p(z_t)}{\ell_t}\right|.
\end{equation}
If \(d<s/2\), then $x$ and $y$ stay on one side of zero and
\(|z_t|\ge s/4\). Thus \(|p''(z_t)|\le C_\alpha s^{\alpha-2}\),
and the error in linear interpolation satisfies
\[
 |p(z_t)-\ell_t|\le C_\alpha d^2s^{\alpha-2}.
\]
If \(d\ge s/2\), then
\(p(z_t)\) and \(\ell_t\) lie in \([1,1+s+s^\alpha]\). It follows
that
\[
 \left|1-\frac{p(z_t)}{\ell_t}\right|
 \le\min(1,s+s^\alpha)\le 2s^\alpha \leq 8 d^2 s^{\alpha-2}.
\]
Since \(\ell_t\ge1\), \eqref{c2:eq:interpolation} gives
\eqref{c2:eq:B-bound} in both cases. This bound is locally
integrable on \(\R^2\) as \(\alpha>0\), and \(G_*\) is smooth
away from zero. Thus, Proposition~\ref{c2:prop:criterion} proves that $(F_*, G_*)$ is a positive pair. 
\end{proof}

\subsection{The Baire category argument}

We first give the Baire category argument which yields Theorem~\ref{thm:generic}.

\begin{proof}[Proof of Theorem~\ref{thm:generic}]
    We first prove the assertion for normalized positive pairs. Fix a nonempty bounded open interval $I\subset\R$,
$0<\beta\leq1$ and a positive integer $M$. Define
\[
 \mathcal H^G_{I,\beta,M}
 =\{(F,G)\in\Pset: |G'(x)-G'(y)|\le M|x-y|^\beta
                         \text{ for all }x,y\in I\}.
\]
By Theorem~\ref{thm:c1}, \(G\in C^1(\R)\). Hence the bound on
\(G'\) is equivalent to
\begin{equation}\label{c2:eq:holder-closed}
 |G(x+r)-G(x)-G(y+r)+G(y)|\le Mr|x-y|^\beta
\end{equation}
for \(r>0\) and \(x,x+r,y,y+r\in I\). Indeed, the mean value theorem implies \eqref{c2:eq:holder-closed}. Conversely, divide \eqref{c2:eq:holder-closed} by
\(r\) and let \(r\downarrow0\). Since \eqref{c2:eq:holder-closed} is preserved under uniform limits, \(\mathcal H^G_{I,\beta,M}\) is closed in $\mathcal{P}$.

To prove that \(\mathcal H^G_{I,\beta,M}\) has empty interior,
take \((F,G)\) in this set and fix \(x_0\in I\). Choose the pair
\((F_*,G_*)\) of Proposition~\ref{c2:prop:holder-seed} with
\(\alpha=\beta/2\). We need to build an approximating sequence of pairs in $\mathcal{P}$ such that the symbols are not in $C^{1, \beta}(I)$. The challenge is to preserve positivity of the approximating pairs. For this we use the idea from \cite[Section 6]{FH} to mollify by another positive pair. For \(a>0\) and \(0<\varepsilon<1\), put
\begin{align*} 
 F_a(\xi)&=\int_\R F(\xi-at) F_*'(t) dt
         =\int_\R F_*((\xi-t)/a) F'(t) dt,\\
 G_\varepsilon(x)&=(1-\varepsilon)G(x)
                  +\varepsilon G_*(a(x-x_0)).
\end{align*}
The two expressions for \(F_a\) agree by commutativity of
convolution. The first gives \(C(F_a,G)\ge0\) by averaging
translates of \(F\). Indeed, recall the operator $M_a$ which is the multiplication operator with $e^{iax}$. Then we have $M_a P M_a^*=P-a$, $M_a Q M_a^*=Q$ and therefore
\begin{align*}
    C(F(\cdot-a), G)=i [F(P-a), G(Q)] = M_a i [F(P), G(Q)] M_a^* = M_a C(F, G) M_a^*\geq 0.
\end{align*} 
Averaging positive operators yields a positive operator.
The second representation of $F_a$ gives
\(C(F_a,G_*(a(\,\cdot-x_0)))\ge0\) by a similar argument.
Thus \((F_a,G_\varepsilon)\in\Pset\). 
As $F$ is uniformly continuous and $\Vert F\Vert_\infty \leq 1$ we get by dominated convergence \(\|F_a-F\|_\infty\to0\) as
\(a\downarrow0\), and \(\|G_\varepsilon-G\|_\infty\le\varepsilon\).

Since \(G\in C^{1,\beta}(I)\), if \(G_\varepsilon\) also belonged
to \(C^{1,\beta}(I)\), then so would
\[
 G_*(a(\,\cdot-x_0))
 =\varepsilon^{-1}\bigl(G_\varepsilon-(1-\varepsilon)G\bigr).
\]
This contradicts \eqref{c2:eq:holder-cusp}, since the interval \(a(I-x_0)\)
contains zero and \(\alpha<\beta\). Hence
\(G_\varepsilon\notin C^{1,\beta}(I)\), and
\(\mathcal H^G_{I,\beta,M}\) is nowhere dense.

Let \(\mathcal I\) be the collection of nonempty bounded open
intervals with rational endpoints. The conditions in
\eqref{intro:pair-space} are preserved under uniform convergence,
so \(\Pset\) is a closed subset of \(C_b(\R)^2\) and is therefore complete.
By the Baire category theorem,
\[
 \mathcal R^G
 =\bigcap_{I\in\mathcal I}\ \bigcap_{n,M\ge1}
    \bigl(\Pset\setminus\mathcal H^G_{I,1/n,M}\bigr)
\]
is a dense \(G_\delta\) set. Any H\"older bound of order
\(\beta>0\) on an open interval implies one of order \(1/n\le\beta\)
with an integer bound on a smaller interval in \(\mathcal I\).

By \eqref{eq:commutator and fourier},
\((F,G)\mapsto \mathcal{T}(F,G)=(G,1-F(-\,\cdot))\) is an isometric homeomorphism
of \(\Pset\) which interchanges the roles of $F$ and $G$. Since $\mathcal T(\mathcal R^G)$ consists precisely of the normalized positive pairs for which the first derivative $F'$ fails to be Hölder continuous of any positive order on every
nonempty open interval, we conclude that
\[
 \mathcal R=\mathcal R^G\cap\mathcal T(\mathcal R^G)
\]
is a dense $G_\delta$ subset of $(\Pset,d_\infty)$.

Finally, let $\mathfrak P_\infty$ denote the space of all
positive pairs equipped with the product $L^\infty$ topology.
By Theorem~\ref{thm:c1}, every $(f,g)\in\mathfrak P_\infty$
has a unique representation
\begin{equation}\label{full:parametrization}
 f=A+aF,\qquad g=B+bG,
\end{equation}
where $(F,G)\in\Pset$, $A,B\in\R$ and $ab>0$.
Indeed, $A=f(-\infty)$, $B=g(-\infty)$, $a=[f]$ and $b=[g]$.
Since the limits at infinity depend continuously on the symbols
in the uniform norm, this parametrization defines a homeomorphism
\begin{equation}\label{full:product}
 \mathfrak P_\infty\simeq
 \Pset\times\R^2\times\{(a,b)\in\R^2:ab>0\}.
\end{equation}
Under this homeomorphism, $\mathcal R_\infty$ corresponds to
\[
 \mathcal R\times\R^2\times\{(a,b)\in\R^2:ab>0\},
\]
since multiplication by a nonzero constant preserves Hölder
continuity. Hence $\mathcal R_\infty$ is a dense $G_\delta$
subset of $\mathfrak P_\infty$.
\end{proof}

\begin{remark}
Although $\mathcal R$ is a dense $G_\delta$ subset of $\Pset$,
its complement is also dense. In fact, every normalized positive
pair can be approximated uniformly by smooth normalized positive
pairs. Indeed, if $\varphi_\varepsilon$ is a standard nonnegative
mollifier, then
\[
 (F*\varphi_\varepsilon,G*\varphi_\varepsilon)\in\Pset,
\]
since independent translations of the two symbols preserve
positivity of the commutator. The assertion follows from the
uniform continuity of $F$ and $G$.
\end{remark}

\begin{proof}[Proof of Corollary~\ref{thm:nowhere-dense}]
The set \(\mathfrak K\) of normalized commutators arising from Kato pairs is
trace-norm closed by Proposition~\ref{cl:kato-closed}.
By Proposition~\ref{cl:topologies}, its preimage in \(\Pset\)
is closed as well.

Every symbol in a Kato pair is real analytic on \(\R\).
Consequently, the normalized Kato pairs are disjoint from the
dense set \(\mathcal R\) of Theorem~\ref{thm:generic}.
They therefore have empty interior. Since they are closed,
they are nowhere dense in \(\Pset\); the same conclusion
holds for \(\mathfrak K\) in \(\mathfrak C\).

Theorem~\ref{thm:closure} identifies the closure of the finite-rank
subclass with \(\mathfrak K\). Finally, addition of constants,
multiplication by positive factors, and the common change of sign
in \eqref{full:parametrization} preserve the property of being a Kato pair.
Under the homeomorphism \eqref{full:product}, the full set of
Kato pairs is therefore the product of the set of normalized Kato pairs
with the parameter space. Products with this space preserve
relative closedness and nowhere density, proving the assertion
in \(\mathfrak P_\infty\).
\end{proof}

\section*{Acknowledgements}

During the preparation of this work, the authors used OpenAI’s ChatGPT and
Anthropic’s Claude to assist with developing and critically examining mathematical arguments,
identifying relevant literature, and revising parts of the exposition. Additionally, ChatGPT contributed the key idea to use the meromorphic continuation in the proof of Theorem~\ref{thm:finite}. The authors independently
checked the mathematical arguments and bibliographic references retained in the final manuscript
and take full responsibility for its content.

\bibliographystyle{amsplain}
\bibliography{refs}
\end{document}